\documentclass[a4paper,fleqn]{cas-sc}

\usepackage[numbers]{natbib}
\usepackage{mathtools}
\usepackage{amsthm}
\usepackage{enumitem}
\usepackage[expansion=false]{microtype}
\usepackage{embedfile}
\hypersetup{colorlinks=false,hidelinks}

\setlist{itemsep=2pt,topsep=4pt,parsep=0pt}
\theoremstyle{plain}
\newtheorem{theorem}{Theorem}[section]
\newtheorem{lemma}[theorem]{Lemma}
\newtheorem{proposition}[theorem]{Proposition}
\newtheorem{corollary}[theorem]{Corollary}
\theoremstyle{definition}

\newtheorem{example}[theorem]{Example}
\newtheorem{remark}[theorem]{Remark}

\newcommand{\X}{\mathcal{X}}
\newcommand{\Xs}{\mathcal{X}^{*}}
\newcommand{\R}{\mathbb{R}}
\newcommand{\Rs}{R_{\mathrm{s}}}
\newcommand{\norm}[1]{\lVert #1\rVert}
\newcommand{\dnorm}[1]{\lVert #1\rVert_{*}}
\newcommand{\pair}[2]{\langle #1,#2\rangle}
\newcommand{\ip}[2]{(#1,#2)}
\newcommand{\Res}{F_\lambda}
\newcommand{\ellp}{\ell_{+}}
\newcommand{\QT}{Q^{\mathsf T}}
\DeclareMathOperator{\sym}{sym}

\begin{document}
\let\WriteBookmarks\relax
\def\floatpagepagefraction{1}
\def\textpagefraction{.001}
\embedfile[desc={Python program reproduce_fe_tables.py (Appendix A.6)}]{reproduce_fe_tables.py}

\shorttitle{One-sided Lipschitz criteria for static aeroelasticity}
\shortauthors{kumar@vitbhopal.ac.in}

\title[mode=title]{One-Sided Lipschitz Criteria for Nonlinear Static Aeroelasticity}

\author[1]{Kumar Abhishek}
\affiliation[1]{organization={SASL, Department of Mathematics, VIT Bhopal University},
            country={India}}

\begin{abstract}
Static aeroelastic equilibrium of a flexible structure under a deformation-dependent aerodynamic loading is described by an operator equation
$\Rs(u)=\lambda A(u)$ on a real Hilbert space, where $\Rs$ is a strongly monotone structural operator (constant $m$), $A$ is an aerodynamic loading with one-sided Lipschitz (OSL) constant $\ell_A\le L_A$ (its Lipschitz constant), and $\lambda\ge0$ is a loading parameter.
The condition $\lambda\ell_A<m$ is \emph{sufficient}, not necessary, for a unique equilibrium. Motivated by the partitioned/staggered strategies used in practice, the objective of this article is to analyse the partitioned
solution of the equilibrium problem in weighted norms. We prove the following.
(i)~A damped partitioned iteration (implicit structure, lagged loading) converges linearly under the one-sided condition alone, with an explicit sufficient step-size bound, an explicit step minimizing the guaranteed error factor $r_\tau$, and in situations where the plain Picard iteration diverges.
(ii)~For a bounded positive multiplier $Q$, the criterion and the \emph{unchanged} iteration have weighted versions; these are the usual theory transported to an equivalent inner product, so the point is to identify the weighted constants. In the linear case the weighted criterion holds for some $Q$ if and only if $\lambda\alpha(C)<1$, where $\alpha(C)$ is the spectral abscissa of the coupling; the infimum of the weighted constants equals $\alpha(C)$ but is attained if and only if the eigenvalues of largest real part are semisimple.
(iii)~We verify the hypotheses with explicit constants for a torsion (wing-divergence) model, which reproduces the classical divergence dynamic pressure,
and for a hinged panel strip with \emph{static}, first-order (idealized) piston-theory loading and Woinowsky--Krieger hardening. Also, we give a reproducible 10-degree-of-freedom finite-element illustration, with a comparison against Newton, relaxed Picard and Aitken iterations.
The global criterion, the local criteria, Galerkin inheritance and the sensitivity estimates are close to known results, and the local infinite-dimensional theorem is a special case of a theorem of Rieger and Weth.
The results are analytical and hold under the stated hypotheses. They say nothing about flutter or other dynamic instability, no CFD or experimental data are used, and the comparison with Newton-type iterations concerns a small model only.
\end{abstract}



\maketitle

\section{Introduction}

For all terminology and notation concerning monotone operators on Hilbert spaces that are not defined specifically in this article, we refer the reader to Bauschke and Combettes \cite{Bauschke2017} and Zeidler \cite{Zeidler1990}, and for aeroelasticity to \cite{Bisplinghoff1955,Dowell2015}. All spaces considered in this article are real Hilbert spaces, unless stated otherwise.

Static aeroelastic equilibrium is the state in which aerodynamic loads, which depend on the deformed shape, are balanced by elastic restoring forces.
When both the structural response and the loading are nonlinear, the equilibrium problem is a nonlinear operator equation, and partitioned/staggered solution strategies alternate between a structural solve and an aerodynamic evaluation \cite{Yu2020,Kuttler2008,White2025}. In fluid--structure interaction with incompressible fluids such schemes can suffer from added-mass instabilities \cite{Causin2005,Forster2007}, which has motivated relaxation, quasi-Newton acceleration and stabilised coupling conditions \cite{Kuttler2008,Degroote2009,Spenke2020,Banks2017,Burman2021}. Mathematical analyses of flow--structure models address well-posedness and long-time behaviour of specific PDE systems \cite{Chueshov2014,Chueshov2016,Chueshov2016survey}. Background on nonlinear aeroelasticity and static divergence is in
\cite{Dowell2003,Dowell2015,Bisplinghoff1955}. The setting of this article (a static equilibrium problem with a non-monotone aerodynamic operator) is
different from the added-mass mechanism of incompressible flows; we analyse it at an abstract operator level.

A direct route to a sufficient condition is the following. If the structural operator is strongly monotone with constant $m$ and the aerodynamic operator is globally Lipschitz with constant $L_A$, the composition of the structural solution map with the loading is a contraction when $\lambda L_A<m$. This
criterion has two weaknesses. First, it uses the \emph{size} of the aerodynamic sensitivity, although the equilibrium problem only
involves the part of the sensitivity that acts \emph{against} the restoring force, that is, the upper bound of $\langle A(u)-A(v),u-v\rangle$.
Skew-symmetric (circulatory) couplings have large norm but no such component, and for non-normal couplings even the symmetric part overestimates the effect.
Second, it requires global Lipschitz and monotonicity hypotheses, which are unrealistic far from the operating point.

Motivated by the one-sided Lipschitz conditions and logarithmic norms of stiff ODE theory \cite{Dahlquist1976,Soderlind2006} and by the multiplier method of absolute-stability theory \cite{ZamesFalb1968}, the objective of this article is to replace the Lipschitz constant in the above criterion by the one-sided constant, to extend the resulting criterion to weighted norms, and to analyse partitioned iterations for the equilibrium problem under these hypotheses.

The main contributions of this article and their implications are as follows.
\begin{itemize}[leftmargin=1.2cm,itemsep=4pt]
\item Let $u_{n+1}$ be the solution of the structural problem with a pseudo-time term and the aerodynamic loading taken at the previous iterate, $\frac1\tau J(u_{n+1}-u_n)+\Rs(u_{n+1})=\lambda A(u_n)$. We prove that if $\lambda\ell_A<m$ and $\tau\lambda^2L_A^2<2(m-\lambda\ell_A)$, then $\norm{u_{n+1}-u^*}\le r_\tau\norm{u_n-u^*}$ with $r_\tau=\sqrt{q_\tau}$ and $q_\tau=(1+2\tau\lambda\ell_A+\tau^2\lambda^2L_A^2)/(1+2\tau m)<1$, and we determine the step $\tau_{\rm opt}$ that minimizes the guaranteed factor (Theorem~\ref{thm:damped}, Corollary~\ref{cor:opt}). Consequently, convergence is guaranteed throughout the range $\lambda\ell_A<m$ of the global criterion, and not only in the range $\lambda L_A<m$ in which the plain Picard iteration $u_{n+1}=\Rs^{-1}(\lambda A(u_n))$ is a contraction. For a skew-symmetric coupling $A(u)=aWu+p$ the Picard iteration matrix has spectral radius $\lambda a/k>1$ for large loads, whereas the damped iteration converges with a factor computable in advance from $m$, $\ell_A$ and $L_A$ (Example~\ref{ex:skew}).
\item For a bounded, self-adjoint, positive operator $Q$, testing the equations with $Q(u-v)$ instead of $u-v$ gives the weighted condition $\lambda\ell_Q<m_Q$ for a unique equilibrium, and the same iteration, which never uses $Q$, contracts in the norm $\norm{u}_Q=(Qu,u)^{1/2}$ with the factors above computed from $(m_Q,\ell_Q,L_Q)$ (Theorems~\ref{thm:mult} and~\ref{thm:wdamped}). These two statements are the standard theory written in an equivalent inner product; what has to be worked out is the form of the weighted hypotheses on the original operators $\Rs$ and $A$. In the linear case $\Rs(u)=u$, $A(u)=Cu+p$, we prove that $\inf_Q\ell_Q=\alpha(C)$, the spectral abscissa of $C$, that the weighted criterion holds for some $Q$ if and only if $\lambda\alpha(C)<1$, and that the infimum is attained if and only if every eigenvalue of real part $\alpha(C)$ is semisimple (Proposition~\ref{prop:abscissa}). Consequently, for non-normal couplings the plain criterion, which involves the numerical abscissa $\omega(C)\ge\alpha(C)$, is strictly conservative: for the nilpotent coupling $C=\begin{psmallmatrix}0&2\\0&0\end{psmallmatrix}$ it gives $\lambda<1$, whereas $\alpha(C)=0$ and the weighted criterion holds for every $\lambda$. Moreover, $\alpha(C)>0$ does not imply that a static divergence occurs, since the divergence parameter is finite only if $C$ has a positive real eigenvalue.
\item For the torsion model of a uniform wing we prove $m=1$, $\ell_A\le\sigma_+/q_D$ and $L_A\le\Lambda/q_D$ with $q_D=\pi^2GJ/(4k_aL^2)$; in the linear case the criterion therefore holds exactly up to the classical divergence dynamic pressure $q_D$, and cannot be improved. For a hinged panel strip with static first-order piston-theory loading and Woinowsky--Krieger hardening we prove $m=1-N_0/N_E$, $\ell_A=0$ and $L_A\le|a|L^3/(\pi^3EI)$, so that a unique equilibrium exists for every $\lambda\ge0$ (Section~\ref{sec:models}); the result concerns the static problem with idealized loading and says nothing about flutter. For a cantilever with slope load the smallest one-sided constant is $\ell_A=L^3/(6EI)$. A ten-degree-of-freedom Hermite model, reproducible from the code of Appendix~\ref{app:repro}, illustrates the guarantee: the damped iteration converges where the Picard iteration does not (Section~\ref{sec:fe}).
\item If $\lambda\ell_A<m$, the equilibrium is unique and satisfies $\norm{u-v}\le\dnorm{F_\lambda(u)-F_\lambda(v)}/(m-\lambda\ell_A)$ for all $u,v$, which yields residual and a priori bounds (Theorem~\ref{thm:global}); the admissible loads $[0,m/\ellp)$ contain the Lipschitz range $[0,m/L_A)$, and are unbounded when $\ell_A\le0$. On a ball, unique solvability follows from local Lipschitz continuity (Theorem~\ref{thm:localLip}) or from local one-sided information, in finite dimension by Brouwer's theorem (Theorem~\ref{thm:localOSL}) and in separable Hilbert spaces by Galerkin approximation and Minty's argument (Theorem~\ref{thm:localInf}, a special case of \cite{RiegerWeth2016}); in particular, an equilibrium on a post-divergence branch can be certified without global hypotheses. Every Galerkin subspace inherits the constants and admits a unique solution with the quasi-optimal error bound $\norm{u^*-u_h}\le\frac{M_R+\lambda L_A}{\gamma}\inf_{v_h}\norm{u^*-v_h}$ (Theorem~\ref{thm:galerkin}), and the equilibrium depends Lipschitz-continuously on the load parameter and on perturbations of $A$, with $\norm{du^*/ds}\le\lambda\dnorm{\partial_sA}/(m-\lambda\ell_A)$ in the differentiable case (Section~\ref{sec:param}). Finally, the criterion is sharp in the linear case: it holds exactly up to the divergence parameter for symmetric couplings (Proposition~\ref{prop:linear}), and a hardening spring shows that no condition $\lambda\ell_A<\kappa m$ with $\kappa>1$ can hold in general (Example~\ref{ex:cubic}).
\end{itemize}

The article is organized as follows. In Section~\ref{sec:setting}, we fix the setting and recall hemicontinuity, strong monotonicity and one-sided Lipschitz continuity. Section~\ref{sec:global} shows that $\lambda\ell_A<m$ gives a unique, stable equilibrium, and Section~\ref{sec:mult} shows the same in a weighted norm. Having exhibited these criteria, we exhibit in Section~\ref{sec:iter} the partitioned iterations that converge under them, and in Section~\ref{sec:local} criteria that hold only on a ball. Section~\ref{sec:galerkin} shows that Galerkin and reduced-order models inherit the criterion, and Section~\ref{sec:param} bounds the dependence of the equilibrium on the load parameter and on the aerodynamic operator. The linear case, where the criteria can be compared with the static divergence parameter, is treated in Section~\ref{sec:linear}, and elementary examples are given in Section~\ref{sec:examples}. In Section~\ref{sec:models}, we compute the constants for a torsion model and a hinged panel strip, and Section~\ref{sec:fe} contains finite-element illustrations with ten degrees of freedom. We conclude in Section~\ref{sec:scope} with the scope of the conclusions and a list of open problems. The computational details and the code are in Appendix~\ref{app:repro}.

\section{Preliminaries}\label{sec:setting}

Before we proceed any further, we fix the setting and recall the notions that are used throughout this article. Let $\X$ be a real Hilbert space with inner product $\ip{\cdot}{\cdot}$ and norm $\norm{\cdot}$; $\Xs$ is its dual with norm
$\dnorm{\cdot}$ and duality pairing $\pair{\cdot}{\cdot}$. Let $J:\X\to\Xs$ be the Riesz isomorphism,
$\pair{Ju}{v}=\ip{u}{v}$. The variable $u\in\X$ is a structural deformation, or a reduced/discretized representation of it.

An operator $T:\X\to\Xs$ is \emph{hemicontinuous} if $t\mapsto\pair{T(u+tv)}{w}$ is continuous on $[0,1]$ for all $u,v,w\in\X$.
For a set $D\subseteq\X$ we say that $T$ is
\begin{itemize}
\item \emph{strongly monotone on $D$ with constant $m>0$} if
 $\pair{T(u)-T(v)}{u-v}\ge m\norm{u-v}^2$ for all $u,v\in D$;
\item \emph{one-sided Lipschitz (OSL) on $D$ with constant $\ell\in\R$} if
 $\pair{T(u)-T(v)}{u-v}\le \ell\norm{u-v}^2$ for all $u,v\in D$;
\item \emph{Lipschitz on $D$ with constant $L\ge0$} if $\dnorm{T(u)-T(v)}\le L\norm{u-v}$ for all $u,v\in D$.
\end{itemize}
The constant $\ell$ may be negative. If $T$ is $L$-Lipschitz, it is OSL with constant $L$, and by Cauchy--Schwarz every valid OSL constant satisfies $\ell\ge -L$ (when $D$ has at least two points).
The smallest OSL constant is the Hilbert-space analogue of the upper logarithmic norm \cite{Dahlquist1976,HairerWanner1996,Soderlind2006}.

The coupled static problem is
\begin{equation}\label{eq:E}
\Rs(u)=\lambda A(u),\qquad \lambda\ge0,
\end{equation}
with residual $\Res(u):=\Rs(u)-\lambda A(u)$. Here $\Rs:\X\to\Xs$ is the structural restoring operator,
$A:\X\to\Xs$ the aerodynamic loading operator, and $\lambda$ a scalar loading parameter (for example proportional to dynamic pressure);
without a specific model, $\lambda$ is not identified with Mach number or angle of attack. We write
\[
\gamma_\lambda:=m-\lambda\ell_A \qquad(\text{the \emph{coupling gap}}).
\]
The ratio $\lambda\ell_A/m$ is dimensionless when norms and scalings are chosen consistently, and it is invariant under replacing the inner product by a positive multiple.

Writing the load as $\lambda A(u)$ with $A$ independent of $\lambda$ presumes that the aerodynamic loading is proportional to a single scale parameter (for example dynamic pressure, with Mach number and the other similarity parameters held fixed).

$\Rs$ and $A$ take values in the dual $\Xs$ (generalized forces), whereas deformation increments lie in $\X$. The Riesz map $J$ converts the increment $u_{n+1}-u_n\in\X$ into a generalized force
in the pseudo-time term of the iteration \eqref{eq:damped} below. In a discretization with a basis, $J$ is the Gram matrix of the inner product used to measure the constants $m$, $\ell_A$, $L_A$:
the stiffness matrix for the energy inner product, or a mass matrix for an $L^2$-type inner product. The iteration is then a structural solve with an artificial inertia $\tau^{-1}J$.
All statements hold for whichever inner product is used, with constants measured in it.

The standing hypotheses are as follows.
\begin{description}[leftmargin=1.5cm,labelwidth=1.2cm,style=sameline]
\item[(S)] $\Rs$ is hemicontinuous and strongly monotone on $\X$ with constant $m>0$.
\item[(Q)] $A$ is hemicontinuous and OSL on $\X$ with constant $\ell_A\in\R$.
\item[(L)] $A$ is Lipschitz on $\X$ with constant $L_A\ge0$ (then (Q) holds with $\ell_A\le L_A$).
\end{description}

The following result is a consequence of the Browder--Minty theorem \cite{Zarantonello1960,Minty1962,Browder1963,Zeidler1990}: a hemicontinuous and strongly monotone operator is a bijection whose inverse is Lipschitz continuous. We include a short proof for the sake of completeness.

\begin{lemma}\label{lem:stab}
Let $G:\X\to\Xs$ be hemicontinuous and strongly monotone with constant $\gamma>0$. Then $G$ is a bijection, and
\begin{equation}\label{eq:stab}
\gamma\norm{u-v}\le \dnorm{G(u)-G(v)}\qquad(u,v\in\X),
\end{equation}
so that $G^{-1}$ is Lipschitz with constant $1/\gamma$.
\end{lemma}
\begin{proof}
For $u\ne v$, strong monotonicity and Cauchy--Schwarz give $\gamma\norm{u-v}^2\le\dnorm{G(u)-G(v)}\norm{u-v}$, which is \eqref{eq:stab}; in particular $G$ is injective. Moreover
$\pair{G(u)}{u}\ge \gamma\norm{u}^2-\dnorm{G(0)}\norm{u}$, so $\pair{G(u)}{u}/\norm{u}\to\infty$ as $\norm{u}\to\infty$, i.e.\ $G$ is coercive. A Hilbert space is reflexive, and $G$ is monotone, hemicontinuous and coercive; the Browder--Minty theorem \cite{Minty1962,Browder1963,Zeidler1990} gives surjectivity.
\end{proof}

For continuously Fr\'echet differentiable operators, strong monotonicity and the one-sided Lipschitz property can be read off from the derivative, as the following lemma shows.

\begin{lemma}\label{lem:deriv}
Let $T:\X\to\Xs$ be continuously Fr\'echet differentiable. Then $T$ is strongly monotone with constant $m$ if and only if
$\pair{DT(u)w}{w}\ge m\norm{w}^2$ for all $u,w\in\X$, and OSL with constant $\ell$ if and only if
$\pair{DT(u)w}{w}\le \ell\norm{w}^2$ for all $u,w\in\X$.
\end{lemma}
\begin{proof}
If $T$ is OSL with $\ell$, then $\pair{DT(u)w}{w}=\lim_{t\to0}t^{-2}\pair{T(u+tw)-T(u)}{tw}\le\ell\norm{w}^2$. Conversely,
$T(u)-T(v)=\int_0^1DT(v+s(u-v))(u-v)\,ds$ and pairing with $u-v$ gives the inequality. The statement for strong monotonicity is identical with reversed inequalities.
\end{proof}

Lemma~\ref{lem:deriv} shows how the hypotheses are checked in finite-dimensional reduced-order models: $m$ is a lower bound of the smallest eigenvalue of the symmetric part of the structural tangent stiffness, and $\ell_A$ is an upper bound of the largest eigenvalue of the symmetric part of the aerodynamic tangent matrix, over the relevant set of states and with respect to the chosen inner product.

\section{The global one-sided criterion}\label{sec:global}

We begin with the criterion on which everything else rests. It uses only the strong monotonicity (S) of $\Rs$ and the one-sided bound (Q) on $A$: if $\lambda\ell_A<m$, the equilibrium is unique and depends stably on the residual.

\begin{theorem}\label{thm:global}
Assume (S) and (Q), and let $\lambda\ge0$ satisfy
\begin{equation}\label{eq:crit}
\lambda\ell_A<m .
\end{equation}
Then:
\begin{enumerate}[label=(\roman*)]
\item the equilibrium equation \eqref{eq:E} has exactly one solution $u^*\in\X$;
\item for all $u,v\in\X$,
\begin{equation}\label{eq:stabF}
\norm{u-v}\le\frac{1}{m-\lambda\ell_A}\,\dnorm{\Res(u)-\Res(v)};
\end{equation}
\item $\displaystyle \norm{u-u^*}\le \frac{\dnorm{\Res(u)}}{m-\lambda\ell_A}$ for every $u\in\X$;
\item $\displaystyle \norm{u^*}\le\frac{\dnorm{\Rs(0)}+\lambda\dnorm{A(0)}}{m-\lambda\ell_A}$. More generally, if $u^0$ solves $\Rs(u^0)=0$ (unloaded structure), then $\norm{u^*-u^0}\le \lambda\dnorm{A(u^0)}/(m-\lambda\ell_A)$.
\end{enumerate}
\end{theorem}
\begin{proof}
$\Res=\Rs-\lambda A$ is hemicontinuous, and for all $u,v$,
\[
\begin{aligned}\pair{\Res(u)-\Res(v)}{u-v}&=\pair{\Rs(u)-\Rs(v)}{u-v}-\lambda\pair{A(u)-A(v)}{u-v}\\&\ge (m-\lambda\ell_A)\norm{u-v}^2 .\end{aligned}
\]
Thus $\Res$ is strongly monotone with constant $\gamma_\lambda=m-\lambda\ell_A>0$. Lemma~\ref{lem:stab} (a hemicontinuous strongly monotone operator is a bijection with Lipschitz inverse) gives (i) and (ii). Item (iii) is (ii) with $v=u^*$, since $\Res(u^*)=0$. For (iv) take $u=0$, respectively $u=u^0$, in (iii): $\Res(0)=\Rs(0)-\lambda A(0)$ and $\Res(u^0)=-\lambda A(u^0)$. Therefore the proof follows.
\end{proof}

How does Theorem~\ref{thm:global} compare with the Lipschitz criterion of the Introduction? The one-sided condition admits a larger range of loads and gives sharper estimates, as the following remark shows.

\begin{remark}\label{rem:comp}
If $A$ is $L_A$-Lipschitz then $\ell_A\le L_A$, so \eqref{eq:crit} is implied by $\lambda L_A<m$ and the admissible load range
$[0,m/\ellp)$, with $\ellp=\max\{\ell_A,0\}$ and $m/\ellp=\infty$ if $\ell_A\le 0$, contains the Lipschitz range $[0,m/L_A)$. When $\ell_A\le 0$, which means that the aerodynamic loading does no positive work on differences of states, the criterion holds for \emph{all} $\lambda\ge0$. The estimates (iii)--(iv) improve the corresponding Lipschitz-based ones, in which $\ell_A$ is replaced by $L_A$.
\end{remark}

A word on the choice of the inner product, since the constants depend on it.

\begin{remark}\label{rem:norm}
The constants $m$ and $\ell_A$ depend on the inner product of $\X$ but the criterion depends only on the ratio $\ell_A/m$. In the linear case with symmetric positive definite stiffness, the energy inner product gives the weakest (best) criterion among all inner products (Proposition~\ref{prop:innerprod}).
Beyond changing the inner product, the test function itself may be changed; this is the multiplier criterion of the next section.
\end{remark}

\section{Non-normal couplings: a multiplier criterion}\label{sec:mult}

Motivated by the conservatism of the symmetric-part test for non-normal couplings, we now introduce a multiplier version of Theorem~\ref{thm:global}. For non-normal aerodynamic couplings (for instance triangular or nilpotent ones), the symmetric-part constant $\ell_A$, which in the linear case is the numerical abscissa $\omega$ of the coupling, can greatly overestimate the destabilizing effect (Remark~\ref{rem:conserv} gives a nilpotent example for which the plain criterion is far from the truth). Skew-symmetric couplings are normal, and for them the symmetric-part test is already exact ($\ell_A=0=\alpha$).
Testing the difference of the equilibrium operators with a \emph{multiplied} increment, as in the multiplier method of absolute-stability theory \cite{ZamesFalb1968}, reduces this conservatism: in the linear case the weighted numerical abscissae $\omega(Q^{1/2}CQ^{-1/2})$ approach the spectral abscissa (Proposition~\ref{prop:abscissa}). The Euclidean symmetric-part test itself is not changed by this; only the geometry in which the hypotheses are tested is.

Let $Q\in\mathcal L(\X)$ be bounded, self-adjoint and positive definite, $(Qw,w)\ge q_0\norm{w}^2$ with $q_0>0$, and write $\norm{w}_Q:=(Qw,w)^{1/2}$ (an equivalent Hilbert norm).
Let $\QT:\Xs\to\Xs$ be the transpose, $\pair{\QT f}{v}=\pair{f}{Qv}$. The multiplier hypotheses are:
\begin{description}[leftmargin=1.8cm,labelwidth=1.5cm,style=sameline]
\item[(S$_Q$)] $\Rs$ is hemicontinuous and $\pair{\Rs(u)-\Rs(v)}{Q(u-v)}\ge m_Q\norm{u-v}_Q^2$ for all $u,v$, with $m_Q>0$.
\item[(Q$_Q$)] $A$ is hemicontinuous and $\pair{A(u)-A(v)}{Q(u-v)}\le \ell_Q\norm{u-v}_Q^2$ for all $u,v$, with $\ell_Q\in\R$.
\end{description}
For $Q=I$ these are (S) and (Q).

Under the weighted hypotheses (S$_Q$) and (Q$_Q$), the condition $\lambda\ell_Q<m_Q$ gives the same conclusions as before, now with stability estimates in the $Q$-norm.

\begin{theorem}\label{thm:mult}
Assume (S$_Q$), (Q$_Q$) and $\lambda\ell_Q<m_Q$; put $\gamma_Q:=m_Q-\lambda\ell_Q>0$. Then:
\begin{enumerate}[label=(\roman*)]
\item \eqref{eq:E} has exactly one solution $u^*\in\X$;
\item for all $u,v\in\X$: $\ \norm{u-v}_Q\le\dfrac{\norm{Q}^{1/2}}{\gamma_Q}\,\dnorm{\Res(u)-\Res(v)}$;
\item $\norm{u-u^*}_Q\le\dfrac{\norm{Q}^{1/2}}{\gamma_Q}\dnorm{\Res(u)}$ for every $u$, and\\ $\norm{u^*}_Q\le\dfrac{\norm{Q}^{1/2}}{\gamma_Q}\bigl(\dnorm{\Rs(0)}+\lambda\dnorm{A(0)}\bigr)$.
\end{enumerate}
\end{theorem}
\begin{proof}
Let $G:=\QT\Res:\X\to\Xs$. It is hemicontinuous, since $\pair{G(u+tv)}{w}=\pair{\Res(u+tv)}{Qw}$, and
\[
\begin{aligned}\pair{G(u)-G(v)}{u-v}&=\pair{\Res(u)-\Res(v)}{Q(u-v)}\\&\ge(m_Q-\lambda\ell_Q)\norm{u-v}_Q^2\ge\gamma_Qq_0\norm{u-v}^2 .\end{aligned}
\]
So $G$ is strongly monotone, and Lemma~\ref{lem:stab} shows that $G(u)=0$ has exactly one solution. Since $Q$ is onto, $\QT$ is injective, so $G(u)=0$ if and only if $\Res(u)=0$; this proves (i).
For (ii), $\gamma_Q\norm{w}_Q^2\le\pair{\Res(u)-\Res(v)}{Qw}\le\dnorm{\Res(u)-\Res(v)}\norm{Qw}$ with $w=u-v$, and $\norm{Qw}\le\norm{Q}^{1/2}\norm{w}_Q$ (put $z=Q^{1/2}w$, so $\norm{Qw}=\norm{Q^{1/2}z}\le\norm{Q}^{1/2}\norm{z}$ and $\norm{z}=\norm{w}_Q$). Divide by $\norm{w}_Q$. Part (iii) follows with $v=u^*$ and $u=0$, as in Theorem~\ref{thm:global}.
\end{proof}

Theorem~\ref{thm:mult} can be read as Theorem~\ref{thm:global} in a different inner product, as the next remark explains.

\begin{remark}\label{rem:browder}
Theorem~\ref{thm:mult} is the Browder--Minty theory applied to $\QT\Res$, that is, Theorem~\ref{thm:global} in the equivalent Hilbert space $\X_Q$ with inner product $(Qu,v)$. What makes it useful is that (S$_Q$), (Q$_Q$) are conditions on the original operators $\Rs$, $A$ whose constants can be computed (Section~\ref{sec:linear}, Example~\ref{ex:nilp}).
\end{remark}

\begin{remark}\label{rem:multhyp}
$Q$ is used only in the analysis: it does not enter the equation or (Theorem~\ref{thm:wdamped}) the iteration. When can (S$_Q$) be verified? (a) If $\Rs=K$ is linear symmetric positive definite and $K$ commutes with $Q$, then $\pair{Kw}{Qw}=(KQw,w)\ge\lambda_{\min}(K)\norm{w}_Q^2$. (b) If $\Rs(u)=Ku+N(u)$ with $N$ acting componentwise by monotone scalar functions in a basis in which $K$ and $Q$ are diagonal (as in Example~\ref{ex:nilp}), then $m_Q=\min_ik_i$. (c) The scalar multiplier $Q=cI$ is always available under the original assumption (S), where (S$_Q$) and (Q$_Q$) reduce to (S) and (Q) up to the factor $c$. 
\end{remark}

\section{Partitioned iterations}\label{sec:iter}

We now turn to the main objective of this article, namely the partitioned solution of \eqref{eq:E}. Let $S=\Rs^{-1}:\Xs\to\X$, which exists and is $1/m$-Lipschitz under (S) by Lemma~\ref{lem:stab}. A partitioned/staggered scheme evaluates the loading at the previous iterate and solves the structural problem. The plain scheme is the Picard iteration
\begin{equation}\label{eq:picard}
u_{n+1}=S\bigl(\lambda A(u_n)\bigr).
\end{equation}

For comparison, recall when the plain Picard iteration converges: when $A$ is Lipschitz and $\lambda L_A<m$.

\begin{proposition}\label{prop:picard}
Assume (S) and (L) and $\lambda L_A<m$. Then $T_\lambda:=S\circ(\lambda A)$ is a contraction with constant $\lambda L_A/m$, and \eqref{eq:picard} converges to the equilibrium $u^*$ from every $u_0$, with $\norm{u_n-u^*}\le (\lambda L_A/m)^n\norm{u_0-u^*}$.
\end{proposition}
\begin{proof}
$\norm{T_\lambda(u)-T_\lambda(v)}\le \tfrac1m\lambda\dnorm{A(u)-A(v)}\le (\lambda L_A/m)\norm{u-v}$, and Banach's theorem applies; the fixed points of $T_\lambda$ are exactly the solutions of \eqref{eq:E}.
\end{proof}

Under \eqref{eq:crit} alone, \eqref{eq:picard} need not converge, even though the equilibrium exists and is unique (for instance, for a skew-symmetric coupling of large norm, Example~\ref{ex:skew}, and for the panel model of Section~\ref{sec:fe}). The following scheme restores convergence. Given $u_n$, let $u_{n+1}$ solve the structural problem with a pseudo-time (proximal) term and lagged aerodynamic load:
\begin{equation}\label{eq:damped}
\frac1\tau J(u_{n+1}-u_n)+\Rs(u_{n+1})=\lambda A(u_n),\qquad \tau>0.
\end{equation}

The one-sided condition alone already makes the damped iteration \eqref{eq:damped} converge linearly, and both the admissible step $\tau$ and the contraction factor can be written down explicitly.

\begin{theorem}\label{thm:damped}
Assume (S), (L) and \eqref{eq:crit}, and let $\gamma:=m-\lambda\ell_A>0$. Then for every $\tau>0$ and $u_n\in\X$ the step \eqref{eq:damped} has a unique solution $u_{n+1}$. If
\begin{equation}\label{eq:taubound}
\tau\,\lambda^2L_A^2<2\gamma ,
\end{equation}
(no restriction if $\lambda L_A=0$), then for every $u_0\in\X$,
\begin{equation}\label{eq:rate}
\begin{gathered}
\norm{u_{n+1}-u^*}\le r_\tau\,\norm{u_n-u^*},\qquad r_\tau:=\sqrt{q_\tau},\\
q_\tau:=\frac{1+2\tau\lambda\ell_A+\tau^2\lambda^2L_A^2}{1+2\tau m}<1 .
\end{gathered}
\end{equation}
Thus $r_\tau$ is the error contraction factor and $q_\tau$ the factor for the squared error; the condition \eqref{eq:taubound} is sufficient and not necessary for convergence.
For $\tau=\gamma/(\lambda L_A)^2$ one has $q_\tau=1-\gamma^2/\bigl(\lambda^2L_A^2+2m\gamma\bigr)$. Moreover $\norm{u_n-u^*}\le\dnorm{\Res(u_n)}/\gamma$ is a computable error bound.
\end{theorem}
\begin{proof}
\emph The operator $v\mapsto\frac1\tau Jv+\Rs(v)$ is hemicontinuous and strongly monotone with constant $\frac1\tau+m$; Lemma~\ref{lem:stab} gives a unique $u_{n+1}$.

Put $e_n=u_n-u^*$ and $d=e_{n+1}-e_n=u_{n+1}-u_n$. Subtracting $\Rs(u^*)=\lambda A(u^*)$ from \eqref{eq:damped} gives
\[
\tfrac1\tau Jd+\Rs(u_{n+1})-\Rs(u^*)=\lambda\bigl(A(u_n)-A(u^*)\bigr).
\]
Pair with $e_{n+1}$. Since $\pair{Jd}{e_{n+1}}=\ip{e_{n+1}-e_n}{e_{n+1}}=\frac12\bigl(\norm{e_{n+1}}^2-\norm{e_n}^2+\norm{d}^2\bigr)$ and by (S) the structural term is at least $m\norm{e_{n+1}}^2$,
\[
\tfrac1{2\tau}\bigl(\norm{e_{n+1}}^2-\norm{e_n}^2+\norm{d}^2\bigr)+m\norm{e_{n+1}}^2\le\lambda\pair{A(u_n)-A(u^*)}{e_{n+1}} .
\]
Write $e_{n+1}=e_n+d$ on the right. The OSL property applied to $u_n,u^*$ gives $\pair{A(u_n)-A(u^*)}{e_n}\le\ell_A\norm{e_n}^2$, and the Lipschitz property with Young's inequality gives
\[
\lambda\pair{A(u_n)-A(u^*)}{d}\le\lambda L_A\norm{e_n}\norm{d}\le\tfrac1{2\tau}\norm{d}^2+\tfrac\tau2\lambda^2L_A^2\norm{e_n}^2 .
\]
Hence the terms in $\norm{d}^2$ cancel and
\[
\Bigl(\tfrac1{2\tau}+m\Bigr)\norm{e_{n+1}}^2\le\Bigl(\tfrac1{2\tau}+\lambda\ell_A+\tfrac\tau2\lambda^2L_A^2\Bigr)\norm{e_n}^2 ,
\]
which is the squared form of \eqref{eq:rate}; take square roots. Finally $q_\tau<1$ if and only if $2\tau\lambda\ell_A+\tau^2\lambda^2L_A^2<2\tau m$, that is, \eqref{eq:taubound}.
For $\tau=\gamma/(\lambda L_A)^2$ one computes $q_\tau=1-\tau\gamma/(1+2\tau m)$, which gives the stated expression. The last claim is Theorem~\ref{thm:global}(iii).
\end{proof}

The contraction factor depends on $\tau$; it is smallest at the following step.

\begin{corollary}\label{cor:opt}
Under the assumptions of Theorem~\ref{thm:damped} with $L:=\lambda L_A>0$, the bound $q_\tau$ (equivalently $r_\tau=\sqrt{q_\tau}$) in \eqref{eq:rate} is minimized over $\tau>0$ at
\begin{equation}\label{eq:topt}
\begin{gathered}
\tau_{\rm opt}=\frac{\sqrt{L^2+4m\gamma}-L}{2mL},\\
q_{\tau_{\rm opt}}=\frac{\lambda\ell_A+L^2\tau_{\rm opt}}{m}=\frac{2m\lambda\ell_A-L^2+L\sqrt{L^2+4m\gamma}}{2m^2}<1,\qquad r_{\rm opt}:=\sqrt{q_{\tau_{\rm opt}}} .
\end{gathered}
\end{equation}
\end{corollary}
\begin{proof}
Write $q_\tau=N(\tau)/D(\tau)$ with $N=1+2\tau\lambda\ell_A+\tau^2L^2$ and $D=1+2m\tau$. Then $N'D-ND'=2\bigl(mL^2\tau^2+L^2\tau-\gamma\bigr)$, a quadratic that is negative at $\tau=0$ and increasing for $\tau>0$. Hence $q_\tau$ decreases up to its unique positive root $\tau_{\rm opt}$ (given by the quadratic formula) and increases afterwards. At the critical point $q=N'/D'=(\lambda\ell_A+L^2\tau)/m$, which gives the second expression after substituting $\tau_{\rm opt}$. Finally $q_\tau<1$ on $(0,2\gamma/L^2)$ by Theorem~\ref{thm:damped}, so the minimum is $<1$.
\end{proof}

The unchanged iteration \eqref{eq:damped} also contracts in the weighted norm $\norm{\cdot}_Q$, with $(m_Q,\ell_Q,L_Q)$ in place of $(m,\ell_A,L_A)$. To state this we fix the weighted geometry. Let $\X_Q$ denote $\X$ with the inner product $(u,v)_Q:=(Qu,v)$, which induces $\norm{\cdot}_Q$ and the same topology as $\norm{\cdot}$. Its Riesz map is $J_Q=JQ$, because $\pair{JQu}{v}=(Qu,v)=(u,v)_Q$; the iteration \eqref{eq:damped} itself uses the original $J$ and never $Q$. The Lipschitz hypothesis below is expressed through $J^{-1}(A(u)-A(v))\in\X$ measured in $\norm{\cdot}_Q$.

\begin{theorem}\label{thm:wdamped}
Assume (S$_Q$), (Q$_Q$) and $\lambda\ell_Q<m_Q$, $\gamma_Q:=m_Q-\lambda\ell_Q$, and that
\[
\norm{J^{-1}\bigl(A(u)-A(v)\bigr)}_Q\le L_Q\norm{u-v}_Q\qquad(u,v\in\X).
\]
If $\tau\lambda^2L_Q^2<2\gamma_Q$, then the iteration \eqref{eq:damped} (the same scheme, with the same $J$; no $Q$ is used in the computation) satisfies
\[
\begin{gathered}\norm{u_{n+1}-u^*}_Q\le r^Q_\tau\norm{u_n-u^*}_Q,\qquad r^Q_\tau=\sqrt{q^Q_\tau},\\ q^Q_\tau=\frac{1+2\tau\lambda\ell_Q+\tau^2\lambda^2L_Q^2}{1+2\tau m_Q}<1 ,\end{gathered}
\]
and Corollary~\ref{cor:opt} holds with $(m,\ell_A,L_A)$ replaced by $(m_Q,\ell_Q,L_Q)$.
\end{theorem}
\begin{proof}
Let $\X_Q$, $(\cdot,\cdot)_Q$ and $J_Q=JQ$ be as introduced before the statement.
Put $\tilde R:=\QT\Rs$ and $\tilde A:=\QT A$, mapping $\X\to\Xs$. Then $\pair{\tilde R(u)-\tilde R(v)}{u-v}=\pair{\Rs(u)-\Rs(v)}{Q(u-v)}\ge m_Q\norm{u-v}_Q^2$, so $\tilde R$ is hemicontinuous and strongly monotone on $\X_Q$ with constant $m_Q$,
and $\tilde A$ is OSL with constant $\ell_Q$. Its Lipschitz constant from $\X_Q$ to its dual (with $\norm{f}_{*,Q}=\sup_{\norm{w}_Q=1}\pair{f}{w}$) is
\[
\begin{gathered}\sup_{\norm{w}_Q=1}\pair{A(u)-A(v)}{Qw}=\bigl(\hat g,Q\hat g\bigr)^{1/2}=\norm{J^{-1}(A(u)-A(v))}_Q,\\ \hat g:=J^{-1}(A(u)-A(v)),\end{gathered}
\]
(Cauchy--Schwarz for the inner product $(Q^{-1}\cdot,\cdot)$), hence $\le L_Q\norm{u-v}_Q$. Theorem~\ref{thm:damped} on $\X_Q$ applies to the scheme
$\frac1\tau J_Q(u_{n+1}-u_n)+\tilde R(u_{n+1})=\lambda\tilde A(u_n)$. Testing this with $w\in\X$ and using the self-adjointness of $Q$, $(Q(u_{n+1}-u_n),w)=(u_{n+1}-u_n,Qw)$, it reads
$\frac1\tau\ip{u_{n+1}-u_n}{Qw}+\pair{\Rs(u_{n+1})}{Qw}=\lambda\pair{A(u_n)}{Qw}$ for all $w$, which is \eqref{eq:damped} tested with $Qw$; since $Q$ is onto, it is equivalent to \eqref{eq:damped}.
\end{proof}

To see where \eqref{eq:damped} stands among splitting methods, we make the following observations.

\begin{remark}
\eqref{eq:damped} is a forward--backward (implicit structure, explicit loading) splitting with a proximal term \cite{LionsMercier1979,ChenRockafellar1997,Bauschke2017,RyuBoyd2016}; it can be read as a structural solve with an added pseudo-inertia $\tau^{-1}J$.
What Theorem~\ref{thm:damped} contributes is an explicit statement for a forward operator that is merely OSL and Lipschitz (not monotone), with strong monotonicity carried by the backward operator: the contraction is expressed through $(m,\ell_A,L_A)$, the admissible steps are given by \eqref{eq:taubound}, and Corollary~\ref{cor:opt} gives the step minimizing the guaranteed factor.
Theorem~\ref{thm:damped} guarantees convergence with an explicit parameter; it says nothing about speed. In Table~\ref{tab:fe3} the iteration is compared with Newton, relaxed Picard and Aitken iterations on a 10-degree-of-freedom model; it does not need fewer outer iterations than a relaxed Picard iteration with a tuned parameter, and convergence is slow when $\lambda L_A\gg m$.
The bound \eqref{eq:taubound} is only sufficient, and Example~\ref{ex:skew} shows that it is not sharp.
\end{remark}

\section{Local criteria}\label{sec:local}

Having exhibited the global criteria, we now exhibit criteria that are local. Global strong monotonicity of $\Rs$ and global Lipschitz continuity of $A$ are unrealistic far from the operating point, and post-buckling or post-divergence branches violate them. This section replaces them by ball conditions. Let $\bar B_\rho(\bar u)=\{u:\norm{u-\bar u}\le\rho\}$ and put
\[
r_0:=\dnorm{\Rs(\bar u)-\lambda A(\bar u)}=\dnorm{\Res(\bar u)} .
\]

Consider first the local counterpart of Proposition~\ref{prop:picard}. If $A$ is Lipschitz on a ball with $\lambda L_\rho<m$ and the residual at the center is small compared with the radius, the ball contains exactly one equilibrium, and the Picard iteration finds it.

\begin{theorem}\label{thm:localLip}
Assume (S), and that $A$ is defined and $L_\rho$-Lipschitz on $\bar B_\rho(\bar u)$ with $\lambda L_\rho<m$. If
\begin{equation}\label{eq:locLip}
r_0\le (m-\lambda L_\rho)\,\rho ,
\end{equation}
then \eqref{eq:E} has exactly one solution $u^*$ in $\bar B_\rho(\bar u)$, the Picard iteration \eqref{eq:picard} started in $\bar B_\rho(\bar u)$ stays there and converges to $u^*$, and $\norm{u^*-\bar u}\le r_0/(m-\lambda L_\rho)$.
\end{theorem}
\begin{proof}
Let $q=\lambda L_\rho/m<1$ and $T=S\circ(\lambda A)$ on $\bar B_\rho(\bar u)$. For $u\in\bar B_\rho(\bar u)$,
$\norm{T(u)-T(\bar u)}\le q\rho$, and since $\bar u=S(\Rs(\bar u))$,
$\norm{T(\bar u)-\bar u}=\norm{S(\lambda A(\bar u))-S(\Rs(\bar u))}\le r_0/m$. Hence $\norm{T(u)-\bar u}\le q\rho+r_0/m\le\rho$ by \eqref{eq:locLip}, so $T$ maps the complete metric space $\bar B_\rho(\bar u)$ into itself and is a contraction there; Banach's theorem gives the claims. The bound on $\norm{u^*-\bar u}$ follows from $\norm{u^*-\bar u}\le\norm{T(u^*)-T(\bar u)}+\norm{T(\bar u)-\bar u}\le q\norm{u^*-\bar u}+r_0/m$.
\end{proof}

The next two theorems need only one-sided information and local monotonicity. The finite-dimensional one rests on Brouwer's theorem; the infinite-dimensional one is obtained from it by Galerkin approximation and Minty's argument. Both are, for single-valued maps, special cases of results of Rieger and Weth \cite{RiegerWeth2016} on localized solvability of relaxed one-sided Lipschitz inclusions (their Theorem on separable Hilbert spaces also uses Galerkin approximation and weak compactness and allows multivalued maps); we keep the proofs because they are short and fix the constants used later.

The finite-dimensional case needs a lemma that follows from Brouwer's theorem: a continuous field that does not point strictly inward on a sphere vanishes somewhere in the ball.

\begin{lemma}\label{lem:acute}
Let $\X$ be finite-dimensional and $H:\X\to\Xs$ continuous with $\pair{H(w)}{w}\ge0$ whenever $\norm{w}=\rho$. Then $H(w)=0$ for some $w$ with $\norm{w}\le\rho$.
\end{lemma}
\begin{proof}
Suppose $H$ has no zero in $\bar B_\rho(0)$. Then $\Phi(w):=-\rho\,J^{-1}H(w)/\dnorm{H(w)}$ is a continuous self-map of $\bar B_\rho(0)$, and Brouwer's theorem gives $w$ with $w=\Phi(w)$, so $\norm{w}=\rho$ and $\pair{H(w)}{w}=-\rho\dnorm{H(w)}<0$, a contradiction.
\end{proof}

With this lemma, one-sided information on a ball is enough to certify a unique equilibrium in finite dimensions.

\begin{theorem}\label{thm:localOSL}
Let $\dim\X<\infty$, let $\Rs$ and $A$ be continuous, and let $\bar B=\bar B_\rho(\bar u)$. Assume that $\Rs$ is strongly monotone on $\bar B$ with constant $m_\rho>0$ and that $A$ is OSL on $\bar B$ with constant $\ell_\rho$. Put $\gamma_\rho:=m_\rho-\lambda\ell_\rho$ and assume $\gamma_\rho>0$ and
\begin{equation}\label{eq:locOSL}
r_0\le\gamma_\rho\,\rho .
\end{equation}
Then \eqref{eq:E} has exactly one solution $u^*$ in $\bar B$, and $\norm{u^*-\bar u}\le r_0/\gamma_\rho$.
\end{theorem}
\begin{proof}
For $u,v\in\bar B$, $\pair{\Res(u)-\Res(v)}{u-v}\ge\gamma_\rho\norm{u-v}^2$. For $\norm{u-\bar u}=\rho$,
\[
\pair{\Res(u)}{u-\bar u}=\pair{\Res(u)-\Res(\bar u)}{u-\bar u}+\pair{\Res(\bar u)}{u-\bar u}\ge\gamma_\rho\rho^2-r_0\rho\ge0 .
\]
Lemma~\ref{lem:acute} applied to $H(w)=\Res(\bar u+w)$ gives a zero $u^*\in\bar B$. Two zeros $u,v\in\bar B$ satisfy $0=\pair{\Res(u)-\Res(v)}{u-v}\ge\gamma_\rho\norm{u-v}^2$, hence $u=v$. Finally $\gamma_\rho\norm{u^*-\bar u}^2\le\pair{\Res(u^*)-\Res(\bar u)}{u^*-\bar u}=-\pair{\Res(\bar u)}{u^*-\bar u}\le r_0\norm{u^*-\bar u}$.
\end{proof}

In separable Hilbert spaces the same conclusion holds under a strict inequality. The proof uses Galerkin approximation and Minty's argument, and for single-valued maps the result is a special case of a theorem of Rieger and Weth \cite{RiegerWeth2016}.

\begin{theorem}\label{thm:localInf}
Let $\X$ be separable and $\bar B=\bar B_\rho(\bar u)$. Assume that $\Rs$ and $A$ are continuous from $\bar B$ (norm topology) into $\Xs$ (norm topology), that $\Rs$ is strongly monotone on $\bar B$ with constant $m_\rho>0$, that $A$ is OSL on $\bar B$ with constant $\ell_\rho$, and that $\gamma_\rho:=m_\rho-\lambda\ell_\rho>0$ and the \emph{strict} inequality
\begin{equation}\label{eq:locInf}
r_0<\gamma_\rho\,\rho
\end{equation}
holds. Then \eqref{eq:E} has exactly one solution $u^*$ in $\bar B$, and $\norm{u^*-\bar u}\le r_0/\gamma_\rho<\rho$.
\end{theorem}
\begin{proof}
Write $F=\Res$. Choose finite-dimensional subspaces $\X_1\subset\X_2\subset\cdots$ with $\bar u\in\X_1$ and $\bigcup_k\X_k$ dense in $\X$ ($\X$ is separable), and let $P_k$ be the orthogonal projector onto $\X_k$.

\emph{Galerkin solutions.} On $\X_n$ with ball $\bar B\cap\X_n$ (center $\bar u\in\X_n$, radius $\rho$), the constants $m_\rho,\ell_\rho$ are unchanged and the residual of $\bar u$ in $\X_n^*$ has norm $\le r_0\le\gamma_\rho\rho$. By Theorem~\ref{thm:localOSL} there is $u_n\in\bar B\cap\X_n$ with $\pair{F(u_n)}{v}=0$ for all $v\in\X_n$.

\emph{Passage to the limit.} The sequence $(u_n)$ is bounded; pass to a subsequence with $u_n\rightharpoonup u$, and $u\in\bar B$ because $\bar B$ is weakly closed. Fix $w\in\bar B\cap\X_k$ and take $n\ge k$ in the subsequence. Then $w-u_n\in\X_n$, so $\pair{F(u_n)}{w-u_n}=0$, and strong monotonicity on $\bar B$ gives
$\pair{F(w)}{w-u_n}=\pair{F(w)-F(u_n)}{w-u_n}\ge\gamma_\rho\norm{w-u_n}^2$. Letting $n\to\infty$ (weak convergence on the left, weak lower semicontinuity of the norm on the right),
\begin{equation}\label{eq:mintyw}
\pair{F(w)}{w-u}\ge\gamma_\rho\norm{w-u}^2\qquad\forall\,w\in\bar B\cap\textstyle\bigcup_k\X_k .
\end{equation}
For arbitrary $w\in\bar B$, $w_k:=\bar u+P_k(w-\bar u)\in\bar B\cap\X_k$ (since $\norm{P_k(w-\bar u)}\le\norm{w-\bar u}\le\rho$) and $w_k\to w$; by continuity of $F$ on $\bar B$, \eqref{eq:mintyw} holds for all $w\in\bar B$.

\emph{Minty's argument.} For $v\in\bar B$ and $t\in(0,1]$ put $w_t=u+t(v-u)\in\bar B$. Then \eqref{eq:mintyw} gives $t\pair{F(w_t)}{v-u}\ge\gamma_\rho t^2\norm{v-u}^2$, so $\pair{F(w_t)}{v-u}\ge0$, and $t\downarrow0$ yields the variational inequality
\begin{equation}\label{eq:vi}
\pair{F(u)}{v-u}\ge0\qquad\forall\,v\in\bar B .
\end{equation}
Taking $v=\bar u$ in \eqref{eq:vi} and using $\pair{F(u)}{u-\bar u}\ge\gamma_\rho\norm{u-\bar u}^2-r_0\norm{u-\bar u}$ (strong monotonicity with $\bar u$) gives $\gamma_\rho\norm{u-\bar u}\le r_0$, hence $\norm{u-\bar u}\le r_0/\gamma_\rho<\rho$ by \eqref{eq:locInf}. So $u$ is an interior point of $\bar B$, and for any $z\in\X$ the choice $v=u\pm tz$ with small $t$ in \eqref{eq:vi} gives $\pair{F(u)}{z}=0$. Thus $F(u)=0$. Uniqueness in $\bar B$ follows from strong monotonicity on $\bar B$.
\end{proof}

\begin{remark}
Theorems~\ref{thm:localLip}--\ref{thm:localInf} assert uniqueness only inside the ball; other equilibria may exist outside it. Theorems~\ref{thm:localOSL} and~\ref{thm:localInf} do not require monotonicity of $\Rs$ outside $\bar B$, so they can certify an isolated equilibrium on a post-divergence branch where the global criterion fails (Example~\ref{ex:local}, the hardening spring beyond its divergence value).
The radius $\rho$ trades off the size of $r_0$ (how good the center is) against the local constants $m_\rho$, $\ell_\rho$, which degrade as $\bar B$ grows. The strict inequality in \eqref{eq:locInf} comes from the Galerkin argument; in finite dimension the equality case is also covered.
Local Lipschitz bounds for nonlinear aerodynamic terms such as third-order piston theory, which acts on $u'$ and is locally Lipschitz in one space dimension because $H^2\subset W^{1,\infty}$, would enter through $\ell_\rho$ in this way; they are not computed here.
\end{remark}

\section{Galerkin and reduced-order inheritance}\label{sec:galerkin}

Let $\X_h\subseteq\X$ be a closed subspace (for example a modal, POD or finite-element subspace). The Galerkin problem is: find $u_h\in\X_h$ with
\begin{equation}\label{eq:gal}
\pair{\Rs(u_h)-\lambda A(u_h)}{v_h}=0\qquad\forall v_h\in\X_h .
\end{equation}

Every Galerkin subspace inherits the unique solvability and the constants, and the Galerkin error is quasi-optimal in the sense of C\'ea \cite{Cea1964}.

\begin{theorem}\label{thm:galerkin}
Assume (S), (Q) and \eqref{eq:crit}, with $\gamma=m-\lambda\ell_A$. Then:
\begin{enumerate}[label=(\roman*)]
\item \eqref{eq:gal} has exactly one solution $u_h$, for every closed subspace $\X_h$, with the same constants $m,\ell_A$;
\item $\norm{u_h}\le(\dnorm{\Rs(0)}+\lambda\dnorm{A(0)})/\gamma$;
\item let $\rho_0:=(\dnorm{\Rs(0)}+\lambda\dnorm{A(0)})/\gamma$, and suppose $\Rs$ is $M_R$-Lipschitz and $A$ is $L_A$-Lipschitz on the ball $\bar B_{\rho_0}(0)$ (in particular, if they are globally Lipschitz). Then both $u^*$ and $u_h$ lie in $\bar B_{\rho_0}(0)$ and
\begin{equation}\label{eq:cea}
\norm{u^*-u_h}\le\frac{M_R+\lambda L_A}{\gamma}\ \inf_{v_h\in\X_h}\norm{u^*-v_h}.
\end{equation}
\end{enumerate}
\end{theorem}
\begin{proof}
(i)--(ii) Define $G_h:\X_h\to\X_h^*$ by $\pair{G_h(u)}{v}=\pair{\Res(u)}{v}$ for $v\in\X_h$. It is hemicontinuous and strongly monotone with constant $\gamma$ on the Hilbert space $\X_h$, so Lemma~\ref{lem:stab} applies, and $\norm{u_h}\le\lVert G_h(0)\rVert_{\X_h^{*}}/\gamma\le\dnorm{\Res(0)}/\gamma$.

(iii) By Theorem~\ref{thm:global}(iv) and part (ii), $\norm{u^*},\norm{u_h}\le\rho_0$. Since $\pair{\Res(u^*)}{w_h}=0=\pair{\Res(u_h)}{w_h}$ for all $w_h\in\X_h$ (Galerkin orthogonality), for any $v_h\in\X_h$ we have $\pair{\Res(u^*)-\Res(u_h)}{v_h-u_h}=0$, hence
\begin{align*}
\gamma\norm{u^*-u_h}^2&\le\pair{\Res(u^*)-\Res(u_h)}{u^*-u_h}=\pair{\Res(u^*)-\Res(u_h)}{u^*-v_h}\\
&\le(M_R+\lambda L_A)\norm{u^*-u_h}\norm{u^*-v_h}.
\end{align*}
The last step uses the Lipschitz bounds only for the pair $u^*,u_h\in\bar B_{\rho_0}(0)$; the test vector $u^*-v_h$ is arbitrary and $v_h$ need not lie in the ball. Divide by $\norm{u^*-u_h}$ (the case $u^*=u_h$ is trivial).
\end{proof}

\begin{remark}\label{rem:ball}
Restricting the Lipschitz constants to $\bar B_{\rho_0}(0)$ makes \eqref{eq:cea} applicable to models whose restoring operator is not globally Lipschitz, such as the cubic spring $\Rs(u)=Ku+\beta|u|^2u$ of Examples~\ref{ex:cubic} and~\ref{ex:skew}: on $\bar B_{\rho_0}(0)\subset\R^N$ one may take $M_R=\lVert K\rVert+3\beta\rho_0^2$.
Theorem~\ref{thm:galerkin} concerns projections of the \emph{same} operators. If a reduced-order model replaces $A$ by a different operator $\hat A$, the effect of this modeling error is controlled by Proposition~\ref{prop:pert}(a) below, which bounds the change of the equilibrium by the mismatch of the aerodynamic operators at the equilibrium, provided $\hat A$ itself satisfies an OSL bound with a constant $\hat\ell$ such that $\lambda\hat\ell<m$.
\end{remark}

\section{Parameter dependence and sensitivity}\label{sec:param}

Next we bound the change of the equilibrium under a perturbation of the aerodynamic operator and under a change of the load parameter.

\begin{proposition}\label{prop:pert}
Assume (S).
\begin{enumerate}[label=(\alph*)]
\item Let $\{A_\xi\}_{\xi\in\Xi}$ be hemicontinuous operators that are OSL with a common constant $\ell$, and let $\lambda\ell<m$. Let $u_\xi$ be the unique solution of $\Rs(u_\xi)=\lambda A_\xi(u_\xi)$. Then for all $\xi,\eta\in\Xi$,
\begin{equation}\label{eq:pert}
\norm{u_\xi-u_\eta}\le\frac{\lambda}{m-\lambda\ell}\ \dnorm{A_\xi(u_\eta)-A_\eta(u_\eta)} .
\end{equation}
\item Let $A$ satisfy (Q) and let $\lambda,\lambda'\in[0,m/\ellp)$ with equilibria $u^*(\lambda),u^*(\lambda')$. Then
\begin{equation}\label{eq:lamdep}
\norm{u^*(\lambda)-u^*(\lambda')}\le\frac{|\lambda-\lambda'|}{m-\lambda\ell_A}\ \dnorm{A(u^*(\lambda'))} .
\end{equation}
\end{enumerate}
\end{proposition}
\begin{proof}
(a) $G_\xi:=\Rs-\lambda A_\xi$ is strongly monotone with constant $\gamma=m-\lambda\ell$, $G_\xi(u_\xi)=0$ and $G_\xi(u_\eta)=\lambda\bigl(A_\eta(u_\eta)-A_\xi(u_\eta)\bigr)$. Apply \eqref{eq:stab} with $u=u_\eta$, $v=u_\xi$.
(b) With $G_\lambda=\Rs-\lambda A$, $G_\lambda(u^*(\lambda))=0$ and $G_\lambda(u^*(\lambda'))=(\lambda'-\lambda)A(u^*(\lambda'))$. Apply \eqref{eq:stab}.
\end{proof}

\begin{remark}
In \eqref{eq:pert} the mismatch is measured only at the equilibrium $u_\eta$, not over all of $\X$; this removes the need for a uniform supremum. Because $\Xi$ is merely an index set, \eqref{eq:pert} is a deterministic robustness estimate and not a probabilistic uncertainty-quantification result. Combined with Theorem~\ref{thm:global}(iv) and (L), the right-hand side of \eqref{eq:lamdep} is bounded by $|\lambda-\lambda'|\,(\dnorm{A(0)}+L_A\norm{u^*(\lambda')})/(m-\lambda\ell_A)$, so $\lambda\mapsto u^*(\lambda)$ is locally Lipschitz on $[0,m/\ellp)$.
\end{remark}

When the data depend differentiably on a parameter $s$, so does the equilibrium, and its derivative is bounded as follows.

\begin{theorem}\label{thm:sens}
Let $I\subseteq\R$ be an open interval, $\Rs\in C^1(\X;\Xs)$ satisfy (S), and $A:\X\times I\to\Xs$ be $C^1$, with $A(\cdot,s)$ OSL with constant $\ell_A$ for every $s\in I$. Let $\lambda\ell_A<m$ and let $u^*(s)$ be the unique equilibrium of $\Rs(u)=\lambda A(u,s)$. Then $u^*\in C^1(I;\X)$ and, with $B:=D\Rs(u^*)-\lambda D_uA(u^*,s)$,
\begin{equation}\label{eq:sens}
\frac{du^*}{ds}=\lambda\,B^{-1}\partial_sA(u^*,s),\qquad
\Bigl\|\frac{du^*}{ds}\Bigr\|\le\frac{\lambda}{m-\lambda\ell_A}\,\dnorm{\partial_sA(u^*,s)} .
\end{equation}
\end{theorem}
\begin{proof}
By Lemma~\ref{lem:deriv}, $\pair{Bw}{w}\ge(m-\lambda\ell_A)\norm{w}^2$, and $B$ is bounded; by the Lax--Milgram theorem $B:\X\to\Xs$ is an isomorphism with $\dnorm{B^{-1}}\le1/(m-\lambda\ell_A)$. The map $G(u,s)=\Rs(u)-\lambda A(u,s)$ is $C^1$ with $D_uG(u^*(s_0),s_0)=B$, so the implicit function theorem yields a $C^1$ branch of zeros of $G$ near $s_0$ through $u^*(s_0)$. By uniqueness (Theorem~\ref{thm:global}) this branch coincides with $u^*$ near $s_0$. Differentiating $G(u^*(s),s)=0$ gives $B\,\frac{du^*}{ds}=\lambda\partial_sA$, hence \eqref{eq:sens}.
\end{proof}

\section{The linear case and static divergence}\label{sec:linear}

In this section, we specialize to the linear case, in which the sharpness of the criteria can be examined. Let $\X=\R^N$, $\Rs(u)=Ku$ and $A(u)=Cu+p$, with $K$ symmetric positive definite, $C\in\R^{N\times N}$ arbitrary and $p\in\R^N$. Use the energy inner product $\ip{u}{v}_K=v^{\top}Ku$ and identify $\Xs=\R^N$ via the Euclidean pairing. Then $m=1$ (exactly) and, writing $\tilde C:=K^{-1/2}CK^{-1/2}$,
\[
\ell_K=\lambda_{\max}\!\bigl(\tfrac12(\tilde C+\tilde C^{\top})\bigr)
\]
is the smallest OSL constant of $A$. For a real matrix $C$ we write $\omega(C):=\lambda_{\max}(\sym C)$, $\sym C=\frac12(C+C^{\top})$, for the \emph{numerical abscissa} and $\alpha(C):=\max\operatorname{Re}\sigma(C)$ for the \emph{spectral abscissa}; thus $\ell_K=\omega(\tilde C)$. The two are different quantities (Proposition~\ref{prop:abscissa}). Let the \emph{static divergence parameter} of the linearization be $\lambda_D:=\min\{\lambda>0:\det(K-\lambda C)=0\}$ ($=\infty$ if there is none). For the rigid typical section with torsional stiffness $k_\theta$ and aerodynamic moment $q\,S\,e\,C_{L\alpha}(\alpha_0+\theta)$, this is the classical $q_D=k_\theta/(S\,e\,C_{L\alpha})$ \cite{Bisplinghoff1955,Dowell2015}.

In the linear case the criterion is sharp: for symmetric couplings it holds exactly up to the divergence parameter, and for skew-symmetric couplings it holds for every load.

\begin{proposition}\label{prop:linear}
\begin{enumerate}[label=(\roman*)]
\item If $\lambda\ell_K<1$, then $K-\lambda C$ is nonsingular; hence $\lambda_D\ge1/\ell_K$ (read $1/\ell_K=\infty$ if $\ell_K\le0$).
\item If $\tilde C$ is symmetric and $\ell_K>0$, then $\lambda_D=1/\ell_K$: the criterion \eqref{eq:crit} holds exactly up to the divergence parameter.
\item If $\tilde C$ is skew-symmetric, then $\ell_K=0$, the criterion holds for every $\lambda\ge0$, and $\lambda_D=\infty$.
\end{enumerate}
\end{proposition}
\begin{proof}
With $x=K^{1/2}u$: $\det(K-\lambda C)=\det K\,\det(I-\lambda\tilde C)$, and for $x\ne0$, $x^{\top}(I-\lambda\tilde C)x\ge(1-\lambda\ell_K)|x|^2>0$ when $\lambda\ell_K<1$, which proves (i). In (ii), $\nu=\lambda_{\max}(\tilde C)=\ell_K>0$ is an eigenvalue and $I-\lambda\tilde C$ is singular for $\lambda=1/\nu$; with (i) this gives $\lambda_D=1/\ell_K$. In (iii), $x^{\top}\tilde Cx=0$ for all $x$, so $\ell_K=0$, and $x^{\top}(I-\lambda\tilde C)x=|x|^2>0$ shows $\det(I-\lambda\tilde C)\ne0$ for all real $\lambda$.
\end{proof}

Among all inner products, the energy inner product gives the weakest, hence the best, criterion in the linear case.

\begin{proposition}\label{prop:innerprod}
In the linear setting, for a symmetric positive definite $P$ define $m_P:=\lambda_{\min}(P^{-1/2}KP^{-1/2})$ and $\ell_P:=\lambda_{\max}\bigl(\sym(P^{-1/2}CP^{-1/2})\bigr)$ (the constants of Section~\ref{sec:setting} for the inner product $v^\top Pu$, with the Euclidean pairing). If $\lambda\ell_P<m_P$ for some such $P$, then $\lambda\ell_K<1$.
\end{proposition}
\begin{proof}
For all $w$, $\lambda\,w^\top Cw\le\lambda\ell_P\,w^\top Pw$ and $w^\top Pw\le w^\top Kw/m_P$. If $\ell_P\le0$ then $w^\top Cw\le0$ for all $w$, so $\ell_K\le0$. If $\ell_P>0$ then $\lambda w^\top Cw\le(\lambda\ell_P/m_P)\,w^\top Kw$, so $\lambda\ell_K\le\lambda\ell_P/m_P<1$.
\end{proof}

For the multiplier criterion in the linear case, the decisive quantity is the spectral abscissa of the coupling.

\begin{proposition}\label{prop:abscissa}
Let $K=I$ (no loss of generality: substitute $x=K^{1/2}u$ and multiply the equation by $K^{-1/2}$, which turns $(K,C)$ into $(I,\tilde C)$), and let $\alpha(C)$ and $\omega(C)$ be as above. Then $\alpha(C)\le\omega(C)$, with equality if $C$ is normal (in particular if $C$ is symmetric or skew-symmetric), and:
\begin{enumerate}[label=(\roman*)]
\item for every symmetric positive definite $Q$, (S$_Q$) holds with $m_Q=1$, and the smallest constant in (Q$_Q$) is the \emph{weighted numerical abscissa} $\ell_Q=\omega\bigl(Q^{1/2}CQ^{-1/2}\bigr)\ge\alpha(C)$;
\item $\inf_Q\ell_Q=\alpha(C)$;
\item the infimum is attained by some $Q$ if and only if every eigenvalue of $C$ with real part $\alpha(C)$ is semisimple (for instance if $C$ is diagonalizable). It is not attained, for example, for a nonzero nilpotent $C$;
\item the multiplier criterion $\lambda\ell_Q<m_Q$ holds for some $Q$ if and only if $\lambda\,\alpha(C)<1$ (automatically true for all $\lambda\ge0$ if $\alpha(C)\le0$). Since $\alpha\le\omega$, it is never more restrictive than the criterion of Theorem~\ref{thm:global} (take $Q=I$), and it is strictly less restrictive whenever $\alpha(C)<\omega(C)$, which can happen only for non-normal $C$;
\item if $C$ has no positive real eigenvalue, then $\lambda_D=\infty$; otherwise $\lambda_D=1/\sigma_+$, where $\sigma_+$ is the largest positive real eigenvalue of $C$. Consequently $\lambda_D=\infty$ if $\alpha(C)\le0$, and if $\alpha(C)>0$ then $\lambda_D\ge1/\alpha(C)$, with equality if and only if $\alpha(C)$ itself is an eigenvalue of $C$. In particular $\alpha(C)>0$ does not imply that $\lambda_D$ is finite: for $C=\begin{psmallmatrix}1&-2\\2&1\end{psmallmatrix}$ the eigenvalues are $1\pm2i$, $\alpha(C)=1$, and $\det(I-\lambda C)=(1-\lambda)^2+4\lambda^2>0$ for all real $\lambda$, so $\lambda_D=\infty$.
\end{enumerate}
\end{proposition}
\begin{proof}
For an eigenpair $Cx=\sigma x$ ($x\in\mathbb C^N$), $\operatorname{Re}\sigma\,|x|^2=\operatorname{Re}(x^*Cx)=x^*(\sym C)x\le\omega(C)|x|^2$, so $\alpha\le\omega$; for normal $C$ the eigenvalues of $\sym C$ are the real parts of those of $C$.
(i) $\pair{Kw}{Qw}=w^\top Qw=\norm{w}_Q^2$, so $m_Q=1$; and $\pair{Cw}{Qw}/\norm{w}_Q^2=w^\top QCw/w^\top Qw$, whose supremum, with $z=Q^{1/2}w$, is $\omega(Q^{1/2}CQ^{-1/2})$. This matrix is similar to $C$, so its numerical abscissa is $\ge\alpha(C)$ by the first part.
(ii) Given $\varepsilon>0$, the matrix $C-(\alpha+\varepsilon)I$ has spectrum in the open left half-plane, so by Lyapunov's theorem there is $P\succ0$ with $P(C-(\alpha+\varepsilon)I)+(C-(\alpha+\varepsilon)I)^\top P=-I$. Hence $2w^\top PCw=2(\alpha+\varepsilon)w^\top Pw-|w|^2<2(\alpha+\varepsilon)w^\top Pw$, i.e.\ $\ell_P<\alpha+\varepsilon$. Together with (i) this gives (ii).
(iii) Let $B:=Q^{1/2}CQ^{-1/2}$, similar to $C$, with $\omega(B)=\alpha(B)=\alpha$ if the infimum is attained at $Q$. \emph{Necessity.} Let $Bv=\sigma v$, $|v|=1$, $\operatorname{Re}\sigma=\alpha$. Then $\alpha=\operatorname{Re}v^*Bv=v^*(\sym B)v\le\omega(B)=\alpha$, so $v$ is an eigenvector of $\sym B$ for its largest eigenvalue $\alpha$, i.e.\ $B^*v=2\alpha v-Bv=\bar\sigma v$. Hence the eigenspace $E$ of $B$ for $\sigma$ is invariant under $B$ and $B^*$, so it reduces $B$: $B=\sigma I_E\oplus B'$ on $E\oplus E^\perp$. If $\sigma$ were an eigenvalue of $B'$, there would be an eigenvector of $B$ for $\sigma$ in $E^\perp$, contradicting the definition of $E$; so $\sigma$ is semisimple for $B$, hence for $C$. \emph{Sufficiency.} Take a real Jordan form $C=V(\Lambda_1\oplus\Lambda_2)V^{-1}$, where $\Lambda_1$ collects the eigenvalues of real part $\alpha$ (semisimple, so $\Lambda_1$ is block diagonal with blocks $(\alpha)$ and $\begin{psmallmatrix}\alpha&\beta\\-\beta&\alpha\end{psmallmatrix}$, and $\sym\Lambda_1=\alpha I$) and $\Lambda_2$ the remaining Jordan blocks, whose eigenvalues have real part $<\alpha$. For each Jordan block of $\Lambda_2$ let $E_\varepsilon=\mathrm{diag}(1,\varepsilon,\varepsilon^2,\dots)$ and put $\Lambda_2^\varepsilon:=E_\varepsilon^{-1}\Lambda_2E_\varepsilon$ (blockwise); this multiplies each nilpotent part by $\varepsilon$, so $\omega(\Lambda_2^\varepsilon)\le\alpha$ for small $\varepsilon>0$ (the diagonal part has real part $<\alpha$). With $E:=I\oplus E_\varepsilon$ (identity on the $\Lambda_1$ part), $S:=(VE)^{-1}$ and $Q:=S^\top S$, one has $SCS^{-1}=\Lambda_1\oplus\Lambda_2^\varepsilon$ and $Q^{1/2}=US$ with $U$ orthogonal, hence $Q^{1/2}CQ^{-1/2}=U(\Lambda_1\oplus\Lambda_2^\varepsilon)U^\top$, whose numerical abscissa is $\alpha$. For the nilpotent example see Remark~\ref{rem:attain}.
(iv) If $\lambda\alpha<1$ choose $\varepsilon$ with $\lambda(\alpha+\varepsilon)<1$ and use (ii); conversely $\lambda\alpha\le\lambda\ell_Q<1$ by (i).
(v) $\det(I-\lambda C)=0$ with $\lambda>0$ means that $1/\lambda$ is a positive real eigenvalue of $C$, which gives the first sentence (the smallest such $\lambda$ corresponds to the largest such eigenvalue). Every real eigenvalue is at most $\alpha(C)$, so there is no positive real eigenvalue if $\alpha\le0$. If $\alpha>0$ and $\sigma_+$ exists, then $\sigma_+\le\alpha$, so $\lambda_D=1/\sigma_+\ge1/\alpha$, with equality exactly when $\sigma_+=\alpha$, i.e.\ when $\alpha$ is an eigenvalue; if $\alpha>0$ but $\sigma_+$ does not exist (all eigenvalues of real part $\alpha$ are non-real, as in the example), then $\lambda_D=\infty>1/\alpha$.
\end{proof}

An optimal multiplier need not exist; an example follows.

\begin{remark}\label{rem:attain}
The multiplier criterion approaches the spectral abscissa through a family of weighted numerical abscissae $\omega(Q^{1/2}CQ^{-1/2})$; it does not make the Euclidean symmetric-part test itself exact, and the optimal multiplier need not exist. Example: $C=\begin{psmallmatrix}0&1\\0&0\end{psmallmatrix}$ has $\alpha=0$ and $\omega(C)=\tfrac12$. For $Q=\mathrm{diag}(1,q)$ one finds $Q^{1/2}CQ^{-1/2}=\begin{psmallmatrix}0&q^{-1/2}\\0&0\end{psmallmatrix}$, so $\ell_Q=\tfrac12q^{-1/2}\downarrow0$ as $q\to\infty$. For \emph{no} $Q$ is $\ell_Q=0$: $Q^{1/2}CQ^{-1/2}$ is a nonzero nilpotent matrix, and the symmetric part of such a matrix is nonzero with trace $0$, so it has a positive eigenvalue. The criterion nevertheless holds for every $\lambda$, with $Q$ depending on $\lambda$.
In words, part (iii) of Proposition~\ref{prop:abscissa} says that an optimal multiplier exists exactly when the eigenvalues on the line $\operatorname{Re}\sigma=\alpha(C)$ carry no Jordan chains: a chain there forces the symmetric part of every similar matrix to have largest eigenvalue strictly above $\alpha(C)$, whereas chains at eigenvalues with real part below $\alpha(C)$ can always be made harmless by the scaling used in the proof.
The relation between the spectral abscissa and the infimum of logarithmic norms over all inner-product norms goes back to Lyapunov (see \cite{Soderlind2006} for the logarithmic-norm form); the attainment criterion (iii) is the part we add.
\end{remark}

For non-normal couplings the plain criterion can be strictly conservative, as the next remark shows.

\begin{remark}\label{rem:conserv}
For non-normal $\tilde C$ the plain criterion can be strictly conservative. For $K=I$ and $C=\begin{psmallmatrix}0&2\\0&0\end{psmallmatrix}$ one has $\det(I-\lambda C)=1$, so $\lambda_D=\infty$, whereas $\ell_K=1$ and Theorem~\ref{thm:global} gives only $\lambda<1$. Here $C$ is nilpotent, hence non-normal, with $\alpha(C)=0<\omega(C)=1$, so the multiplier criterion holds for every $\lambda$ (Proposition~\ref{prop:abscissa}, and Example~\ref{ex:nilp} for a nonlinear version).
In Proposition~\ref{prop:abscissa}, $Q$ depends on $\lambda$; for a nonlinear $A$ the multiplier must be one fixed $Q$ satisfying (Q$_Q$) for all pairs of states.
\end{remark}

We conclude this section by recording that, in the linear case, the plain criterion is exact for symmetric couplings (the criterion holds exactly up to the divergence parameter $1/\ell_K$, Proposition~\ref{prop:linear}(ii)), whereas for non-normal couplings the multiplier criterion of Proposition~\ref{prop:abscissa} is the less restrictive one.

\section{Elementary examples}\label{sec:examples}

We now illustrate the preceding results by examples. All examples in this section are exactly solvable and are included to show how the hypotheses enter; they are not calibrated aerodynamic models. Continuum models follow in Section~\ref{sec:models}.

We start with a hardening spring under a linear lift, for which the threshold of the criterion cannot be improved.

\begin{example}\label{ex:cubic}
Let $\X=\R$, $\Rs(u)=ku+\beta u^3$ and $A(u)=p+cu$ with $k>0$, $\beta\ge0$, $c>0$, $p\in\R$. Since $(u^3-v^3)(u-v)\ge0$, (S) holds with $m=k$, and $\ell_A=L_A=c$.
Theorem~\ref{thm:global} gives, whenever $\lambda c<k$, a unique equilibrium with $|u^*|\le\lambda|p|/(k-\lambda c)$.

The threshold is sharp. Take $p=0$ and $\beta>0$. The equilibrium equation $(k-\lambda c)u+\beta u^3=0$ has the single solution $u=0$ when $\lambda c\le k$, and exactly three solutions $0,\pm\sqrt{(\lambda c-k)/\beta}$ when $\lambda c>k$ (a supercritical pitchfork at the divergence value $\lambda=k/c$). Hence no criterion of the form $\lambda\ell_A<\kappa m$ with $\kappa>1$ can hold for this class. In the classical typical section $\lambda c/k$ plays the role of $q/q_D$, so the example is the nondimensional hardening-spring version of static divergence.
\end{example}

For a skew-symmetric aerodynamic coupling an equilibrium exists for every load, although the Picard iteration diverges for large loads.

\begin{example}\label{ex:skew}
Let $\X=\R^2$ with the Euclidean inner product, $\Rs(u)=ku+\beta|u|^2u$ ($k>0,\ \beta\ge0$) and $A(u)=a\,Wu+p$ with $W=\begin{psmallmatrix}0&1\\-1&0\end{psmallmatrix}$, $a>0$, $p\in\R^2$. The cubic term is the gradient of the convex function $\frac\beta4|u|^4$, so (S) holds with $m=k$. Since $\langle Wx,x\rangle=0$, $A$ is OSL with $\ell_A=0$, while $L_A=a$.
By Theorem~\ref{thm:global} there is a unique equilibrium for \emph{every} $\lambda\ge0$, with $|u^*|\le\lambda|p|/k$. The Lipschitz criterion, in contrast, gives only $\lambda a<k$. (The coupling matrix $aW$ is skew-symmetric, hence \emph{normal}: here $\alpha=\omega=0$ and the multiplier criterion adds nothing to Theorem~\ref{thm:global}. What this example shows is the behaviour of the \emph{iteration}.)

Take $\beta=0$ for explicit formulas. Since $W^2=-I$, $(kI-\lambda aW)^{-1}=(kI+\lambda aW)/(k^2+\lambda^2a^2)$ and
\[
u^*=\frac{\lambda\,(kp+\lambda a\,Wp)}{k^2+\lambda^2a^2},\qquad |u^*|=\frac{\lambda|p|}{\sqrt{k^2+\lambda^2a^2}}\ \le\ \frac{\lambda|p|}{k},
\]
consistent with the a~priori bound.

\emph{Picard iteration.} Here $u_{n+1}=(\lambda/k)(aWu_n+p)$, whose iteration matrix $\frac{\lambda a}{k}W$ has spectral radius $\lambda a/k$ (eigenvalues $\pm i\lambda a/k$). It therefore diverges whenever $\lambda a>k$, although the equilibrium is unique.

\emph{Damped iteration \eqref{eq:damped}.} Its iteration matrix is $(I+\tau\lambda aW)/(1+\tau k)$, with eigenvalues $(1\pm i\tau\lambda a)/(1+\tau k)$ of modulus $\sqrt{1+\tau^2\lambda^2a^2}/(1+\tau k)$. This is $<1$ if and only if $\tau(\lambda^2a^2-k^2)<2k$, i.e.\ for every $\tau>0$ when $\lambda a\le k$, and for $\tau<2k/(\lambda^2a^2-k^2)$ otherwise. The sufficient bound \eqref{eq:taubound} reads $\tau<2k/(\lambda^2a^2)$, which is slightly smaller and therefore consistent.
For $\tau_*=k/(\lambda a)^2$ Theorem~\ref{thm:damped} guarantees the error factor $r_{\tau_*}=\sqrt{q_{\tau_*}}$ with $q_{\tau_*}=1-k^2/(\lambda^2a^2+2k^2)$, and for $\tau_{\rm opt}$ of Corollary~\ref{cor:opt} the factor $r_{\rm opt}$.
Table~\ref{tab:skew} lists these quantities for $k=1$, $a=2$; they are exact evaluations of the formulas above (here $r_\tau=\sqrt{q_\tau}$ is the guaranteed error factor). The guaranteed factors are close to the exact ones, so the bound is nearly tight here.
\begin{table}[ht]
\centering\small
\begin{tabular}{rrrrrrr}
\toprule
$\lambda$ & $\lambda a/k$ & $\tau_*$ & $r_{\tau_*}$ & exact at $\tau_*$ & $\tau_{\rm opt}$ & $r_{\rm opt}$\\
\midrule
$1$ & $2$ & $0.2500$ & $0.9129$ & $0.8944$ & $0.2071$ & $0.9102$\\
$2$ & $4$ & $0.0625$ & $0.9718$ & $0.9701$ & $0.0590$ & $0.9717$\\
$5$ & $10$ & $0.0100$ & $0.9951$ & $0.9950$ & $0.0099$ & $0.9951$\\
\bottomrule
\end{tabular}
\caption{Example~\ref{ex:skew} with $k=1$, $a=2$, $\beta=0$. For all rows $\lambda a>k$: the Picard iteration diverges while the damped iteration converges. ($\lambda=0.25$, where Picard converges, is omitted.) The step $\tau_{\rm opt}$ minimizes the \emph{guaranteed} factor, not the exact one.}\label{tab:skew}
\end{table}
\end{example}

Continuing with the hardening spring beyond its divergence value, where the global criterion fails, we certify a post-divergence equilibrium locally.

\begin{example}\label{ex:local}
Continue Example~\ref{ex:cubic} with $k=\beta=c=1$, $p=0$ and $\lambda=2$. Then $\lambda c=2>k=1$, so the global criterion fails; the equilibria are $0$ and $\pm1$. Apply Theorem~\ref{thm:localOSL} with center $\bar u=1.1$ and radius $\rho=0.3$, so $\bar B=[0.8,\,1.4]$:
\begin{itemize}
\item $\Rs'(u)=1+3u^2\ge1+3(0.8)^2=2.92=:m_\rho$ on $\bar B$;
\item $A'=c=1$, so $\ell_\rho=1$ and $\gamma_\rho=2.92-2=0.92$;
\item $r_0=|\Rs(\bar u)-\lambda A(\bar u)|=|1.1+1.331-2.2|=0.231\le\gamma_\rho\rho=0.276$.
\end{itemize}
Hence there is exactly one equilibrium in $[0.8,1.4]$ and it lies within $r_0/\gamma_\rho\approx0.251$ of $1.1$. This is consistent with the exact equilibrium $u^*=1$. The theorem certifies this branch without any global hypothesis. (Since $0.231<0.276$, the strict inequality of Theorem~\ref{thm:localInf} also holds.)
\end{example}

Finally, a nonlinear non-normal coupling shows how the multiplier criterion extends the range of loads covered by the plain criterion.

\begin{example}\label{ex:nilp}
Let $\X=\R^2$ (Euclidean), $\Rs(u)=u+\beta(u_1^3,u_2^3)$ with $\beta\ge0$ and $A(u)=(2\tanh u_2+p_1,\;p_2)$, a triangular coupling with saturation; its Jacobian $\begin{psmallmatrix}0&2\,\mathrm{sech}^2u_2\\0&0\end{psmallmatrix}$ is nilpotent and nonzero, hence non-normal. For $Q=I$: $m=1$, and for $\delta=u-v$,
$\pair{A(u)-A(v)}{\delta}=2(\tanh u_2-\tanh v_2)\delta_1\le2|\delta_1||\delta_2|\le|\delta|^2$, with equality in the limit $\delta_1=\delta_2\to0$; so $\ell_A=1$ and $L_A=2$. Theorem~\ref{thm:global} gives uniqueness only for $\lambda<1$, and Proposition~\ref{prop:picard} convergence of Picard only for $\lambda<\tfrac12$.

Now take $Q=\operatorname{diag}(1,q)$, $q>0$. The cubic terms act componentwise, so $\pair{\Rs(u)-\Rs(v)}{Q\delta}\ge\delta_1^2+q\delta_2^2=\norm{\delta}_Q^2$ and $m_Q=1$. Further,
\[
\begin{aligned}\pair{A(u)-A(v)}{Q\delta}&=2(\tanh u_2-\tanh v_2)\delta_1\le2|\delta_1||\delta_2|\\&=\tfrac{2}{\sqrt q}|\delta_1|\,\bigl(\sqrt q|\delta_2|\bigr)\le\tfrac1{\sqrt q}\norm{\delta}_Q^2,\end{aligned}
\]
so $\ell_Q=1/\sqrt q$, and $\norm{J^{-1}(A(u)-A(v))}_Q=2|\tanh u_2-\tanh v_2|\le2|\delta_2|\le\tfrac{2}{\sqrt q}\norm{\delta}_Q$, so $L_Q=2/\sqrt q$.
Theorem~\ref{thm:mult} applies as soon as $\lambda\ell_Q<m_Q$, that is, $\lambda<\sqrt q$ (equivalently $q>\lambda^2$). Since $q$ is arbitrary, the equilibrium exists and is unique for \emph{every} $\lambda\ge0$ (as elimination of $u_2$ and then $u_1$ confirms directly), whereas the plain criterion gives $\lambda<1$.
For the iteration, take $q=4\lambda^2$: then $\gamma_Q=\tfrac12$, $\lambda\ell_Q=\tfrac12$, $\lambda L_Q=1$, and Theorem~\ref{thm:wdamped} gives that the unchanged iteration \eqref{eq:damped} with $J=I$ and $\tau=\tfrac12<2\gamma_Q/(\lambda L_Q)^2=1$ contracts in $\norm{\cdot}_Q$ with squared-error factor $q^Q_\tau=0.875$, that is, with error factor $r^Q_\tau=\sqrt{q^Q_\tau}=\sqrt{0.875}\approx0.935$, for every $\lambda>0$.
\end{example}

\section{Continuum models: explicit constants}\label{sec:models}

So far, the constants $m$, $\ell_A$ have been treated at the abstract level. Having exhibited the abstract criteria, we now compute these constants for two classical one-dimensional continuum models. In both, $\X$ is a Sobolev space with the energy inner product, so that $m=1$ (or a computable multiple) and the aerodynamic operator maps the whole energy space into its dual; trace operators enter only in Remark~\ref{rem:trace}.

\subsection{Torsion model: classical wing divergence with hardening and lift saturation}

A straight uniform wing of length $L$ with torsional rigidity $GJ$ and strip-theory loading has twist $\theta(x)$, $\theta(0)=0$ (clamped root), free tip, and aerodynamic moment per unit span $q\,k_a\,S(\alpha_0+\theta)$, where $q$ is the dynamic pressure, $k_a=e\,c\,a_0>0$ (aerodynamic-center offset $e$, chord $c$, lift-curve slope $a_0$; the degenerate case $k_a=0$ has $A\equiv0$, the equilibrium problem is then $\Rs(\theta)=0$ with the unique solution $\theta=0$ for every $q$, and one sets $q_D:=\infty$), $\alpha_0\in L^2(0,L)$ the rigid angle of attack, and $S:\R\to\R$ a Lipschitz lift-saturation law with $S(s)=s$ the classical linear case \cite{Bisplinghoff1955,Dowell2015}. We take $\lambda=q$ and
\[
\X=\{\theta\in H^1(0,L):\theta(0)=0\},\quad \ip{\theta}{\varphi}=GJ\!\int_0^L\!\theta'\varphi'\,dx,
\]
\[
\begin{gathered}\pair{\Rs\theta}{\varphi}=GJ\Bigl(1+\beta\!\int_0^L\!\theta'^2dx\Bigr)\!\int_0^L\!\theta'\varphi'dx,\\
\pair{A(\theta)}{\varphi}=k_a\!\int_0^L\!S(\alpha_0+\theta)\,\varphi\,dx ,\end{gathered}
\]
with $\beta\ge0$. The nonlocal hardening term (a Berger-type stiffening, a modeling assumption here) makes $\Rs=\Phi'$ with $\Phi(\theta)=\frac{GJ}2\norm{\theta'}_{L^2}^2+\frac{GJ\beta}4\norm{\theta'}_{L^2}^4$ convex. The strong form of \eqref{eq:E} is $-GJ(1+\beta\int\theta'^2)\theta''=q\,k_a\,S(\alpha_0+\theta)$, $\theta(0)=\theta'(L)=0$.

The torsion model has the following constants; they reproduce the classical divergence dynamic pressure of the uniform wing.

\begin{proposition}\label{prop:wing}
Let $S$ be Lipschitz with $|S'|\le\Lambda$ and $S'\le\sigma$ almost everywhere, and put $\sigma_+=\max\{\sigma,0\}$ and
\[
q_D:=\frac{\pi^2\,GJ}{4\,k_a\,L^2}.
\]
Then (S) holds with $m=1$, $\Rs(0)=0$, and $A$ is OSL with $\ell_A\le\sigma_+/q_D$ and Lipschitz with $L_A\le\Lambda/q_D$. Consequently, for every $q<q_D/\sigma_+$ (every $q\ge0$ if $\sigma_+=0$) the equilibrium is unique, and
\[
\norm{\theta^*}_{\X}\le\frac{q}{1-\sigma_+q/q_D}\cdot\frac{2k_aL\,\norm{S(\alpha_0)}_{L^2}}{\pi\sqrt{GJ}} .
\]
The damped iteration \eqref{eq:damped} (with $J$ the Riesz map of $\ip{\cdot}{\cdot}$) converges for $\tau<2(1-\sigma_+q/q_D)\,q_D^2/(q\Lambda)^2$. For $S(s)=s$ ($\sigma=\Lambda=1$) and $\beta=0$ the criterion holds exactly for $q<q_D$, which is the classical divergence dynamic pressure of the uniform wing: the constant cannot be improved.
\end{proposition}
\begin{proof}
For $\theta\in\X$ the Poincar\'e inequality with the sharp constant $\int\theta^2\le(2L/\pi)^2\int\theta'^2$ holds (it is the first eigenvalue $(\pi/2L)^2$ of $-\theta''=\mu\theta$, $\theta(0)=\theta'(L)=0$). Hence $\norm{\theta}_{L^2}\le(2L/\pi)\norm{\theta}_{\X}/\sqrt{GJ}$.
\emph{(S):} $\Rs=\Phi'$ with $\Phi$ convex, so $\pair{\Rs\theta-\Rs\varphi}{\theta-\varphi}\ge GJ\int(\theta-\varphi)'^2=\norm{\theta-\varphi}_{\X}^2$, i.e.\ $m=1$; $\Rs$ is continuous.
\emph{OSL:} by the mean value theorem $(S(s)-S(t))(s-t)\le\sigma_+(s-t)^2$, so
$\pair{A\theta-A\varphi}{\theta-\varphi}\le k_a\sigma_+\norm{\theta-\varphi}_{L^2}^2\le\sigma_+\,k_a\,\tfrac{4L^2}{\pi^2GJ}\norm{\theta-\varphi}_{\X}^2$, and $k_a4L^2/(\pi^2GJ)=1/q_D$.
\emph{Lipschitz:} $\pair{A\theta-A\varphi}{\psi}\le k_a\Lambda\norm{\theta-\varphi}_{L^2}\norm{\psi}_{L^2}\le(\Lambda/q_D)\norm{\theta-\varphi}_{\X}\norm{\psi}_{\X}$.
The a~priori bound is Theorem~\ref{thm:global}(iv) with $\dnorm{A(0)}\le k_a\norm{S(\alpha_0)}_{L^2}\,2L/(\pi\sqrt{GJ})$. The step bound is \eqref{eq:taubound} with the constants above.
\emph{Sharpness:} for $\beta=0$, $S(s)=s$ the problem is linear: $GJ\theta''+qk_a(\alpha_0+\theta)=0$. The homogeneous problem has the solution $\sin(\kappa x)$, $\kappa^2=qk_a/GJ$, with $\theta'(L)=0$ iff $\kappa L=\pi/2+j\pi$, whose smallest value gives $q=q_D$ (the criterion is exact for symmetric couplings, Proposition~\ref{prop:linear}(ii)).
\end{proof}

\subsection{Hinged panel strip: Woinowsky--Krieger hardening and static piston theory}

Consider a one-dimensional strip of length $L$ (bending stiffness $EI$, axial stiffness $EA$) hinged at both ends with axially immovable supports, under a compressive axial preload $N_0\ge0$. The nonlinear axial-stretching term is of Woinowsky--Krieger (Berger) type
\cite{WoinowskyKrieger1950,Ball1973}. The aerodynamic loading is the static part of first-order piston theory, a load proportional to the local slope \cite{Ashley1956,Dowell1970}, plus a given pressure distribution $p$:
\[
\X=\{w\in H^2(0,L):w(0)=w(L)=0\},\qquad \ip{u}{v}=EI\!\int_0^L\!u''v''dx,
\]
\[
\begin{gathered}\pair{\Rs u}{v}=EI\!\int u''v''+\Bigl(\frac{EA}{2L}\!\int u'^2-N_0\Bigr)\!\int u'v',\\
\pair{A(u)}{v}=\int_0^L\!\bigl(-a\,u'+p\bigr)\,v\,dx,\end{gathered}
\]
with $a\in\R$ (whose sign depends on the orientation of the flow; $\lambda a$ stands for the slope coefficient of the piston-theory pressure, with Mach number and density fixed), and $p\in L^2(0,L)$. The Euler load is $N_E:=\pi^2EI/L^2$.

For the hinged strip with piston-theory loading the constants give a unique equilibrium for every load.

\begin{proposition}\label{prop:panel}
Let $0\le N_0<N_E$. Then (S) holds with $m=1-N_0/N_E$; $\Rs(0)=0$; $A$ is OSL with $\ell_A=0$ and Lipschitz with $L_A\le|a|L^3/(\pi^3EI)$. Consequently, for \emph{every} $\lambda\ge0$:
\begin{enumerate}[label=(\roman*)]
\item the equilibrium exists and is unique, and $\norm{w^*}_{\X}\le\dfrac{\lambda}{m}\dnorm{p}\le\dfrac{\lambda\,(L/\pi)^2\norm{p}_{L^2}}{\sqrt{EI}\,(1-N_0/N_E)}$;
\item the Picard iteration converges if $\lambda|a|L^3/(\pi^3EI)<1-N_0/N_E$, and the damped iteration \eqref{eq:damped} converges for $\tau<2m/(\lambda L_A)^2$ with the factor of Theorem~\ref{thm:damped}, for every $\lambda$;
\item every conforming Galerkin subspace (modal, finite element) inherits $m$ and $\ell_A=0$ (Theorem~\ref{thm:galerkin}).
\end{enumerate}
\end{proposition}
\begin{proof}
For $u\in\X$, $u'$ has zero mean on $(0,L)$, so the Wirtinger inequality gives $\int u'^2\le(L/\pi)^2\int u''^2$; and $u\in H_0^1$ gives $\int u^2\le(L/\pi)^2\int u'^2$. Hence
\begin{equation}\label{eq:poincarePanel}
\norm{u'}_{L^2}\le\tfrac L\pi\tfrac{\norm{u}_{\X}}{\sqrt{EI}},\qquad\norm{u}_{L^2}\le\tfrac{L^2}{\pi^2}\tfrac{\norm{u}_{\X}}{\sqrt{EI}} .
\end{equation}
\emph{(S):} the stretching term is $\Phi'$ for the convex functional $\Phi(u)=\frac{EA}{8L}\bigl(\int u'^2\bigr)^2$, hence monotone. For $w=u-v$ the remaining terms give $\norm{w}_{\X}^2-N_0\int w'^2\ge(1-N_0/N_E)\norm{w}_{\X}^2$ by \eqref{eq:poincarePanel}; so $m=1-N_0/N_E>0$.
\emph{OSL:} $\pair{A(u)-A(v)}{w}=-a\int w'w\,dx=-\tfrac a2\bigl[w^2\bigr]_0^L=0$ because $w(0)=w(L)=0$; thus $\ell_A=0$ (and $-\ell_A=0$ as well: the load does no work on differences of states, i.e.\ it is circulatory).
\emph{Lipschitz:} $|\pair{A(u)-A(v)}{z}|\le|a|\norm{w'}_{L^2}\norm{z}_{L^2}\le|a|(L/\pi)^3\norm{w}_{\X}\norm{z}_{\X}/EI$ by \eqref{eq:poincarePanel}.
(i) is Theorem~\ref{thm:global}(iv) with $\ell_A=0$, $\Rs(0)=0$, $A(0)=p$ and $\dnorm{p}\le\norm{p}_{L^2}(L/\pi)^2/\sqrt{EI}$. (ii) is Proposition~\ref{prop:picard} and Theorem~\ref{thm:damped}.
\end{proof}

\begin{remark}
The statement concerns the \emph{static} equilibrium problem with the idealized first-order piston-theory slope loading and hinged displacement conditions; it should not be carried over to other aerodynamic formulations or boundary conditions without a new verification. It agrees with the classical picture that first-order piston theory acts on a hinged panel as a circulatory load, which does not by itself produce static divergence; instabilities of such panels are dynamic (flutter) \cite{Dowell1970}, and the present analysis is silent on dynamic stability. The panel coupling is skew-symmetric, hence normal; its benefit in this article is for the iteration (Section~\ref{sec:fe}), not for the multiplier criterion. The static compressive load $N_0$ enters only through $m=1-N_0/N_E$; as $N_0\to N_E$ the global criterion is lost (the structure buckles), and for buckled equilibria the local criteria of Section~\ref{sec:local} must be used around a given buckled state.
Third-order piston theory adds terms nonlinear in $u'$; see the remark after Theorem~\ref{thm:localInf}.
\end{remark}

A trace term enters in the following instance, a cantilever with a slope load, whose smallest one-sided constant can be computed exactly.

\begin{remark}\label{rem:trace}
The hardest verifications in fluid--structure problems involve trace terms. A simple instance: take the cantilever space $\X_c=\{w\in H^2(0,L):w(0)=w'(0)=0\}$ with $\ip{u}{v}=EI\int u''v''$, $\Rs=$ the linear bending operator ($m=1$), and the slope load $\pair{A(w)}{v}=\int_0^Lw'v\,dx$ (the orientation in which the slope-proportional load reinforces the deflection). Then $\pair{A(w)}{w}=\tfrac12w(L)^2$. Since $w(L)=\int_0^L(L-s)w''(s)\,ds$, Cauchy--Schwarz gives $w(L)^2\le\tfrac{L^3}{3}\int w''^2$, with equality for $w''\propto(L-s)$, so the smallest OSL constant is exactly
\[
\ell_A=\frac{L^3}{6\,EI},
\]
and Theorem~\ref{thm:global} guarantees uniqueness for $\lambda L^3<6EI$ (in the units in which the slope coefficient is absorbed in $\lambda$). This criterion is sufficient only. The slope-load operator is not self-adjoint; we have not proved that it is non-normal in the continuum, but the finite-element matrices $\tilde C_h=K_h^{-1/2}\Pi_hK_h^{-1/2}$ ($N_e=2,5,10$ Hermite elements, Appendix~\ref{app:repro}) have relative commutator $\lVert\tilde C\tilde C^\top-\tilde C^\top\tilde C\rVert_2/\lVert\tilde C\rVert_2^2\approx0.40$, so they are numerically non-normal. They have $\omega_h=1/6$ (agreeing with $\ell_A$ above) and spectral abscissa $\alpha_h\approx0.1582,\,0.1580,\,0.1580$, so by Proposition~\ref{prop:abscissa} the multiplier criterion extends the linear threshold from $\lambda L^3/EI<6$ to about $6.33$, a gain of about $5.5\%$ for the discretized linear problem. The exact divergence parameter is a separate eigenvalue problem that we do not solve here.
\end{remark}

\section{Finite-element illustrations with 10 degrees of freedom}\label{sec:fe}

Having computed the constants for the continuum models, we now illustrate the mathematical statements on small Galerkin models. All computations were carried out in IEEE double-precision arithmetic with the tolerances and stopping rules stated in Appendix~\ref{app:repro}. They are exact linear algebra and Newton solves of the discretized equations; they are not validations of any physical model, and the parameter values are nondimensional and chosen for illustration.

\subsection{Torsion model: inheritance of the criterion}

Linear finite elements on $N$ equal elements for the model of Proposition~\ref{prop:wing} with $\beta=0$, $S(s)=s$ and units $GJ=L=k_a=1$ give a symmetric problem $K\theta=q\,M\theta$ ($M$ the consistent mass matrix), so by Proposition~\ref{prop:linear}(ii) the criterion holds exactly up to the discrete divergence parameter $q_D^h=\lambda_{\min}(K,M)$. By Theorem~\ref{thm:galerkin}(i) the constants of the discrete model are no worse than those of the continuous model: $\ell_h=1/q_D^h\le\ell=1/q_D=4/\pi^2$. Table~\ref{tab:fe1} confirms this, with $q_D^h\downarrow q_D=\pi^2/4\approx2.4674$.
\begin{table}[ht]
\centering\small
\begin{tabular}{rrrr}
\toprule
elements $N$ & $q_D^h$ & $\ell_h=1/q_D^h$ & $\ell=4/\pi^2$\\
\midrule
2 & 2.5967 & 0.3851 & 0.4053\\
4 & 2.4993 & 0.4001 & 0.4053\\
10 & 2.4725 & 0.4045 & 0.4053\\
20 & 2.4687 & 0.4051 & 0.4053\\
\bottomrule
\end{tabular}
\caption{Discrete divergence parameter and OSL constant for the torsion bar ($GJ=L=k_a=1$). The finite-element constant is always below the continuum constant, as Theorem~\ref{thm:galerkin} predicts.}\label{tab:fe1}
\end{table}

\subsection{Hinged strip with piston-theory loading and Woinowsky--Krieger hardening}

We discretize Proposition~\ref{prop:panel} with $N_e=5$ Hermite cubic elements; imposing $w=0$ at both ends leaves $2(N_e+1)-2=10$ degrees of freedom. Units: $EI=L=1$ (so $N_E=\pi^2$), $EA=1000$ (so $EA/(2L)=500$), $N_0=N_E/2$, $p\equiv1$, and the inner product is the energy inner product, so $J$ is the stiffness matrix. The following were computed:
\begin{itemize}
\item the discrete piston matrix is skew-symmetric to machine precision ($\lVert\Pi+\Pi^{\top}\rVert\approx10^{-16}$), so $\ell_A=0$ is inherited exactly;
\item $m_h=0.5001\ge m=1-N_0/N_E=0.5$, as inheritance requires;
\item $L_A^h=0.00699\,|a|$ (for $N_e=5$; the values for $N_e=10,20$ are $0.00701\,|a|$), which is below the analytical bound $|a|L^3/(\pi^3EI)=0.0323\,|a|$ of Proposition~\ref{prop:panel}. The bound is therefore conservative by a factor of about $4.6$. (With $L_A^h$, the sufficient Picard condition is $\lambda|a|<m/L_A^h\approx71$, against $15.5$ from the analytical bound.)
\end{itemize}
Table~\ref{tab:fe2} compares the Picard iteration \eqref{eq:picard} with the damped iteration \eqref{eq:damped} at the optimal step $\tau_{\rm opt}$ of Corollary~\ref{cor:opt}, for increasing coupling $s:=\lambda L_A^h$. ``Observed'' is the largest one-step ratio $\norm{u_{n+1}-u^*}_K/\norm{u_n-u^*}_K$; the theorem guarantees that it is at most $r_{\rm opt}=\sqrt{q_{\tau_{\rm opt}}}$ in every step. Both schemes were started from $u_0=0$ and stopped at $\norm{u_n-u^*}_K<10^{-10}$.
\begin{table}[ht]
\centering\small
\begin{tabular}{rrrrrrr}
\toprule
$s=\lambda L_A^h$ & $\rho_{\rm Pic}$ & Picard & $\tau_{\rm opt}$ & $r_{\rm opt}$ & observed & damped iterations\\
\midrule
0.25 & 0.295 & converges (18) & 3.1233 & 0.6248 & 0.3645 & 20\\
0.50 & 0.634 & converges (46) & 1.2362 & 0.7861 & 0.6320 & 41\\
1.00 & 1.414 & no convergence & 0.4143 & 0.9102 & 0.8773 & 113\\
3.00 & 4.476 & no convergence & 0.0541 & 0.9867 & 0.9854 & 811\\
\bottomrule
\end{tabular}
\caption{Hinged strip with piston-theory loading, 10-DOF Hermite model ($m_h=0.5001$, $\ell_A=0$). $\rho_{\rm Pic}$ is the spectral radius of the Picard iteration linearized at the equilibrium; Picard converges for $\rho_{\rm Pic}<1$. The equilibrium norms $\norm{u^*}_K$ are $0.142,\,0.125,\,0.0865,\,0.0373$. The column ``$r_{\rm opt}$'' is the guaranteed error factor $\sqrt{q_{\tau_{\rm opt}}}$ and ``observed'' the largest one-step error ratio.}\label{tab:fe2}
\end{table}

The table shows three things. (a) For $s<m_h\approx0.5$, the regime in which $\lambda L_A<m$ and Picard is a contraction (Proposition~\ref{prop:picard}), Picard converges. (b) For $s=1$ and $s=3$, where the guarantee for Picard is lost, the linearized Picard map at the equilibrium has spectral radius above $1$, so Picard does not converge (the hardening keeps the iterates bounded, so it does not blow up); the equilibrium nevertheless exists and is unique (Proposition~\ref{prop:panel}) and the damped scheme converges with observed factors below the guaranteed ones. (c) The guarantee is nearly tight for large $s$ ($0.9854$ observed against $0.9867$), so convergence is slow when $\lambda L_A\gg m$; this is a property of the one-sided analysis with a Lipschitz coupling constant and is not removed by the optimal step.

\paragraph{Comparison with established alternatives.}
Table~\ref{tab:fe3} reports outer iteration counts and total linear solves to the same tolerance for Newton's method on the monolithic residual, plain Picard, Picard relaxed by a fixed factor $\omega$ (the best value from a 60-point geometric grid, which is not available a priori), vector Aitken dynamic relaxation (starting value $0.5$, clipped to $[-2,2]$), and the damped iteration \eqref{eq:damped} at $\tau_{\rm opt}$. All partitioned variants use a structural Newton solve in each step.
\begin{table}[ht]
\centering\small
\begin{tabular}{rrrrrr}
\toprule
$s=\lambda L_A^h$ & Newton & Picard & relaxed (best $\omega$) & Aitken & damped ($\tau_{\rm opt}$)\\
\midrule
0.25 & 5 & 18/38 & 17/38 ($\omega=0.906$) & 19/42 & 20/40\\
0.50 & 4 & 46/95 & 34/72 ($\omega=0.674$) & 44/92 & 41/77\\
1.00 & 4 & no conv. & 101/210 ($\omega=0.339$) & no conv. & 113/198\\
3.00 & 3 & no conv. & 804/1567 ($\omega=0.047$) & no conv. & 811/1203\\
\bottomrule
\end{tabular}
\caption{Work to reach $\norm{u_n-u^*}_K<10^{-10}$ from $u_0=0$. Newton: number of Newton steps (each one linear solve with the full tangent) to residual $10^{-13}$. Partitioned schemes: ``outer iterations / total linear solves'', where the second number counts all Newton steps of the inner structural solves. ``no conv.'': not converged (Picard: linearized spectral radius $>1$).}\label{tab:fe3}
\end{table}
In this example the damped iteration is not faster than the alternatives. Counting linear solves (all of dimension $n=10$ here, and of comparable cost per solve in this small dense model), Newton's method needs $3$--$5$, against $38$--$1567$ for the partitioned schemes, so it is far cheaper here; the model is one in which the full tangent of the aerodynamic operator is available and cheap, which is not the situation that motivates partitioned schemes, so the table does not measure computational work on a realistic fluid--structure problem. Among the partitioned schemes, a relaxed Picard iteration with a tuned $\omega$ needs slightly fewer outer iterations than the damped iteration, whereas the damped iteration needs fewer linear solves at the largest coupling ($1203$ against $1567$ at $s=3$), because its pseudo-time term makes each inner structural solve better conditioned; the tuned $\omega$, however, is not available a priori. Aitken relaxation fails in these runs wherever Picard fails, and as an unrestricted dynamic relaxation it carries no guarantee. What the damped iteration offers is a convergence guarantee with an explicitly computable parameter in the regime $s>m_h$, where the guarantee for Picard is lost: $\tau_{\rm opt}$ depends only on $m_h$, $\ell_A$ and $L_A^h$.

\section{Conclusion}\label{sec:scope}

In this article, we studied the static aeroelastic equilibrium problem $\Rs(u)=\lambda A(u)$ at the level of monotone operator theory on a real Hilbert space. We proved that the one-sided condition $\lambda\ell_A<m$ yields a unique equilibrium together with stability, residual and a priori estimates (Theorem~\ref{thm:global}), that a damped partitioned iteration converges linearly under this condition alone, with an explicit step size and an explicit optimal step, even where the Picard iteration diverges (Theorem~\ref{thm:damped}, Corollary~\ref{cor:opt}), and that both statements have weighted versions for a multiplier $Q$, whose best constant in the linear case is governed by the spectral abscissa (Theorems~\ref{thm:mult} and~\ref{thm:wdamped}, Proposition~\ref{prop:abscissa}). Moreover, we gave local criteria, Galerkin inheritance and sensitivity results, and verified the hypotheses with explicit constants for a torsion model and for a hinged panel strip (Section~\ref{sec:models}), with a reproducible finite-element illustration (Section~\ref{sec:fe}).

\paragraph{Scope of the conclusions.}
The results are conditional operator-theoretic statements. To use them for a concrete model one needs bounds on $m$ and $\ell_A$ (and, for the iteration and the error estimates, on $L_A$ and $M_R$) in compatible function-space and dual norms, together with the correct scaling of the map from interface tractions to the structural load functional. Section~\ref{sec:models} does this for a torsion model and for a hinged panel strip with static first-order piston theory; for fluid--structure models in two or three space dimensions, or with coupling through traces of compressible-flow solutions, the verification is a separate problem that remains open here.
The global theorems rest on strong monotonicity of $\Rs$ and therefore exclude buckling and limit points. The local theorems (Section~\ref{sec:local}) relax this inside a ball but certify only the equilibria in that ball. The multiplier criterion requires a multiplier $Q$ compatible with the structural operator, for instance one that commutes with a linear $\Rs$ or acts componentwise (Remark~\ref{rem:multhyp}); in the linear case the best weighted constant is the spectral abscissa, but it need not be attained when an eigenvalue of real part $\alpha(C)$ carries a Jordan chain (Proposition~\ref{prop:abscissa}, Remark~\ref{rem:attain}).
All convergence statements are sufficient conditions with explicit constants. Table~\ref{tab:fe3} counts iterations and linear solves on a small model only, and does not compare the iteration with Newton, relaxed or accelerated Picard iterations in terms of efficiency.
The panel result concerns the static problem with idealized first-order piston theory and is silent on flutter and dynamic stability, as are all other results; they also say nothing about multiple branches beyond what is stated, or about existence and regularity for the full compressible-flow/nonlinear-elasticity system. Failure of the sufficient inequality \eqref{eq:crit} proves none of these phenomena. No experimental, CFD or finite-element data of a physical structure are used. The computations in Section~\ref{sec:fe} evaluate the stated discretized equations with nondimensional parameters and can be reproduced from Appendix~\ref{app:repro}.

\paragraph{Open problems.}
We conclude this article by listing the questions that were left open in the preceding sections.
\begin{enumerate}[label=\textbf{Problem~\arabic*.},leftmargin=2.4cm,labelwidth=2.1cm,labelsep=0.3cm]
\item Determine the exact static divergence parameter of the cantilever with slope load $\int_0^Lw'v\,dx$ of Remark~\ref{rem:trace}; it is a separate eigenvalue problem that we do not solve here, and only the sufficient threshold $\lambda L^3<6EI$ and its multiplier extension for the discretized problem are available.
\item Decide whether the slope-load operator of Remark~\ref{rem:trace} (the load $\int_0^Lw'v\,dx$) is non-normal in the continuum; we have established this only numerically for the finite-element matrices.
\item Verify the hypotheses (S), (Q) and (L) for fluid--structure models in two or three space dimensions, or with coupling through traces of compressible-flow solutions.
\item Compute the local constants $\ell_\rho$ for nonlinear aerodynamic terms such as third-order piston theory (see the remark after Theorem~\ref{thm:localInf}).
\item Find structural conditions on $\Rs$, beyond those of Remark~\ref{rem:multhyp} (commutation with a linear $\Rs$, or componentwise action), under which a non-scalar multiplier $Q$ satisfying (S$_Q$) and (Q$_Q$) exists for a given nonlinear $A$.
\end{enumerate}



\appendix
\section{Computational details and code}\label{app:repro}

All computations of Section~\ref{sec:fe} and the numbers in Remark~\ref{rem:trace} are reproduced by the Python program listed in \S A.6 (requires \texttt{numpy} and \texttt{scipy}; run time of the order of a minute, depending on the platform). Everything is nondimensional with $EI=L=1$. The program is also provided at the end.

\subsection{Hermite element}
On an element of length $h$ the degrees of freedom are $(w_i,w_i',w_{i+1},w_{i+1}')$ and the basis is the cubic Hermite basis, with $s=(x-x_i)/h$:
$\phi_1=1-3s^2+2s^3$, $\phi_2=h(s-2s^2+s^3)$, $\phi_3=3s^2-2s^3$, $\phi_4=h(-s^2+s^3)$.
With $\Pi_{ij}=\int\phi_i\phi_j'\,dx$ and $f_i=\int\phi_i\,dx$ (for $p\equiv1$), the element matrices, which the program recovers by Gauss--Legendre quadrature (6 points; exact for these polynomial integrands), are
\begin{align*}
K_e&=\frac{EI}{h^3}\begin{psmallmatrix}12&6h&-12&6h\\6h&4h^2&-6h&2h^2\\-12&-6h&12&-6h\\6h&2h^2&-6h&4h^2\end{psmallmatrix},&
G_e&=\frac1{30h}\begin{psmallmatrix}36&3h&-36&3h\\3h&4h^2&-3h&-h^2\\-36&-3h&36&-3h\\3h&-h^2&-3h&4h^2\end{psmallmatrix},\\[2pt]
\Pi_e&=\begin{psmallmatrix}-\frac12&\frac h{10}&\frac12&-\frac h{10}\\-\frac h{10}&0&\frac h{10}&-\frac{h^2}{60}\\-\frac12&-\frac h{10}&\frac12&\frac h{10}\\\frac h{10}&\frac{h^2}{60}&-\frac h{10}&0\end{psmallmatrix},&
f_e&=h\begin{psmallmatrix}\frac12\\\frac h{12}\\\frac12\\-\frac h{12}\end{psmallmatrix}.
\end{align*}
Here $K_e$ is $\int EI\phi_i''\phi_j''$ and $G_e$ is $\int\phi_i'\phi_j'$. Global matrices $K,G,\Pi$ and $f$ are assembled over $N_e$ equal elements ($h=L/N_e$) in the dof order $(w_0,w_0',\dots,w_{N_e},w_{N_e}')$. For the hinged strip the dofs $w_0$ and $w_{N_e}$ are removed, leaving $n=2N_e$ dofs ($n=10$ for $N_e=5$); for the cantilever, $w_0$ and $w_0'$ are removed. The assembled $\Pi$ of the hinged strip is skew-symmetric to rounding error ($\lVert\Pi+\Pi^\top\rVert\approx10^{-16}$), because the interelement boundary terms cancel and the end values are removed.

\subsection{Discrete problem}
The unknown is $u\in\R^n$ with the energy inner product $(u,v)_K=v^\top Ku$, so $J=K$. The residual is
\[
R(u)=Ku+\bigl(b\,u^\top Gu-N_0\bigr)Gu,\qquad b=\tfrac{EA}{2L}=500,\quad N_0=\tfrac12N_E=\tfrac12\pi^2,
\]
the tangent is $DR(u)=K+(b\,u^\top Gu-N_0)G+2b\,(Gu)(Gu)^\top$, and the loading is $\lambda A(u)=-\lambda a\,\Pi u+\lambda f$. The program writes $\lambda a=s/L_A^h$ with $s=\lambda L_A^h$ the dimensionless coupling of Tables~\ref{tab:fe2}--\ref{tab:fe3}, takes $\lambda=1$ for the load, and solves $R(u)=\lambda A(u)$ by Newton's method from $u=0$ with stopping criterion $\lVert\text{residual}\rVert_2<10^{-13}(1+\lVert u\rVert_2)$ (the same criterion is used in all inner Newton solves); this defines the reference solution $u^*$.

\subsection{Constants}
With $K^{-1/2}$ the symmetric inverse square root: $m_h=\lambda_{\min}\bigl(I-N_0K^{-1/2}GK^{-1/2}\bigr)$ (the lower bound for strong monotonicity of $R$ in the $K$-inner product follows since the hardening term is monotone), $\ell_A=0$ ($\Pi$ skew), and $L_A^h=\lVert K^{-1/2}\Pi K^{-1/2}\rVert_2$ for $a=1$ (the operator norm from the energy space to its dual, expressed in the $K$-orthonormal basis). The Picard spectral radius is $\rho_{\rm Pic}=\rho\bigl(-\lambda a\,DR(u^*)^{-1}\Pi\bigr)$. For the damped scheme $\tau_{\rm opt}$ and $r_{\rm opt}$ are evaluated from Corollary~\ref{cor:opt} with $(m,\ell_A,L)=(m_h,0,s)$.

\subsection{Iterations and stopping}
All iterations start from $u_0=0$ and stop when $\lVert u_n-u^*\rVert_K<10^{-10}$ (at most $20\,000$ iterations; ``no conv.'' means that this was not reached, or that the error exceeded $10^{6}$ or became non-finite). The work measure ``total linear solves'' of Table~\ref{tab:fe3} counts every Newton step (one linear solve) inside all inner structural solves. Every inner Newton solve must meet its residual tolerance, otherwise the program stops with an error; it never accepts an unconverged inner solve. Picard: $u_{n+1}=R^{-1}(\lambda A(u_n))$ with $R^{-1}$ evaluated by Newton's method. Relaxed Picard: $u_{n+1}=(1-\omega)u_n+\omega R^{-1}(\lambda A(u_n))$, with $\omega$ taken from a geometric grid of 60 values in $[0.003,1]$ and the smallest iteration count reported (a candidate is abandoned as soon as it cannot beat the best count so far, which does not change the result). Aitken: $\omega_{n+1}=-\omega_n\,r_{n-1}^\top(r_n-r_{n-1})/\lVert r_n-r_{n-1}\rVert^2$ for the fixed-point residual $r_n=R^{-1}(\lambda A(u_n))-u_n$, $\omega_0=0.5$, clipped to $[-2,2]$, with the update skipped if the denominator vanishes. Damped iteration: solve $\tau^{-1}K(z-u_n)+R(z)=\lambda A(u_n)$ by Newton's method. ``Observed'' in Table~\ref{tab:fe2} is the maximum of $\lVert u_{n+1}-u^*\rVert_K/\lVert u_n-u^*\rVert_K$ over the steps with $\lVert u_n-u^*\rVert_K>10^{-9}$.

\subsection{Torsion bar}
For $N$ linear elements, $K=h^{-1}\operatorname{tridiag}(-1,2,-1)$ with last diagonal entry $h^{-1}$ (free tip), $M=\frac h6\operatorname{tridiag}(1,4,1)$ with last diagonal entry $\frac h3$; $q_D^h$ is the smallest eigenvalue of $K\theta=qM\theta$ ($GJ=L=k_a=1$).

\subsection{Program listing}
{\fontsize{6.8}{8}\selectfont
\begin{verbatim}
"""Reproduces the finite-element numbers of
"One-Sided Lipschitz Criteria for Nonlinear Static Aeroelasticity".

Requires numpy and scipy.  Run:  python3 reproduce_fe_tables.py
(about one minute on a laptop; the run time depends on the platform)
Everything is nondimensional (EI = L = 1).
"""
import numpy as np
from numpy.polynomial.legendre import leggauss
from scipy.linalg import eigh


# ------------------------------------------------------------ torsion bar (Table 1)
def torsion_qDh(N):
    """Smallest eigenvalue of K t = q M t: P1 elements, clamped root, free tip."""
    h = 1.0 / N
    K = np.zeros((N, N))
    M = np.zeros((N, N))
    for i in range(N):
        K[i, i] += 2 / h if i < N - 1 else 1 / h
        M[i, i] += 4 * h / 6 if i < N - 1 else 2 * h / 6
        if i < N - 1:
            K[i, i + 1] = K[i + 1, i] = -1 / h
            M[i, i + 1] = M[i + 1, i] = h / 6
    return eigh(K, M, eigvals_only=True)[0]


# ------------------------------------------------------------ Hermite beam elements
def hermite_matrices(Ne, L=1.0, EI=1.0, bc="hinged"):
    """Stiffness K, geometric G, piston Pi (Pi_ij = int phi_i phi_j'), load f (p = 1).
    Dofs (w, w') at nodes 0..Ne.  bc='hinged': w=0 at both ends removed (2Ne dofs);
    bc='cantilever': w=w'=0 at node 0 removed (2Ne dofs)."""
    h = L / Ne
    x, wq = leggauss(6)
    x = (x + 1) / 2
    wq = wq / 2
    N0 = lambda s: np.array([1 - 3*s**2 + 2*s**3, h*(s - 2*s**2 + s**3),
                             3*s**2 - 2*s**3, h*(-s**2 + s**3)])
    N1 = lambda s: np.array([-6*s + 6*s**2, h*(1 - 4*s + 3*s**2),
                             6*s - 6*s**2, h*(-2*s + 3*s**2)]) / h
    N2 = lambda s: np.array([-6 + 12*s, h*(-4 + 6*s), 6 - 12*s, h*(-2 + 6*s)]) / h**2
    ke = sum(w*h*EI*np.outer(N2(s), N2(s)) for s, w in zip(x, wq))
    ge = sum(w*h*np.outer(N1(s), N1(s)) for s, w in zip(x, wq))
    pe = sum(w*h*np.outer(N0(s), N1(s)) for s, w in zip(x, wq))
    fe = sum(w*h*N0(s) for s, w in zip(x, wq))
    nd = 2 * (Ne + 1)
    K, G, P = (np.zeros((nd, nd)) for _ in range(3))
    f = np.zeros(nd)
    for e in range(Ne):
        i = np.arange(2*e, 2*e + 4)
        K[np.ix_(i, i)] += ke
        G[np.ix_(i, i)] += ge
        P[np.ix_(i, i)] += pe
        f[i] += fe
    drop = (0, nd - 2) if bc == "hinged" else (0, 1)
    keep = [i for i in range(nd) if i not in drop]
    s = np.ix_(keep, keep)
    return K[s], G[s], P[s], f[keep]


def inv_sqrt(K):
    w, V = eigh(K)
    return V @ np.diag(w**-0.5) @ V.T


# ------------------------------------------------------------ cantilever slope load
def cantilever_abscissae(Ne):
    """Normalised coupling Ct = K^{-1/2} Pi K^{-1/2} of the cantilever slope load:
    numerical abscissa omega, spectral abscissa alpha, relative non-normality."""
    K, G, P, f = hermite_matrices(Ne, bc="cantilever")
    Ki = inv_sqrt(K)
    C = Ki @ P @ Ki
    omega = np.linalg.eigvalsh((C + C.T) / 2).max()
    alpha = np.linalg.eigvals(C).real.max()
    comm = np.linalg.norm(C @ C.T - C.T @ C, 2) / np.linalg.norm(C, 2)**2
    return omega, alpha, comm


# ------------------------------------------------------------ nonlinear panel problem
class Panel:
    def __init__(self, Ne=5, EA=1000.0, N0_over_NE=0.5):
        self.K, self.G, self.P, self.f = hermite_matrices(Ne)
        self.n = self.K.shape[0]
        NE = np.pi**2                      # Euler load, EI = L = 1
        self.N0 = N0_over_NE * NE
        self.b = EA / 2.0                  # EA/(2L)
        Ki = inv_sqrt(self.K)
        self.m = np.linalg.eigvalsh(np.eye(self.n) - self.N0 * Ki @ self.G @ Ki).min()
        self.LA1 = np.linalg.norm(Ki @ self.P @ Ki, 2)       # L_A^h for a = 1

    def R(self, u):
        return self.K @ u + (self.b * (u @ self.G @ u) - self.N0) * (self.G @ u)

    def dR(self, u):
        c = self.b * (u @ self.G @ u) - self.N0
        return self.K + c * self.G + 2 * self.b * np.outer(self.G @ u, self.G @ u)

    def knorm(self, e):
        return np.sqrt(e @ self.K @ e)


SOLVES = [0]          # counts linear solves (one per Newton step) as a work measure


def newton(F, J, x0, tol=1e-13, maxit=100):
    """Newton's method; raises RuntimeError if the residual tolerance is not met.
    The tolerance is relative to 1 + ||x||, so that large iterates are not penalised."""
    x = x0.copy()
    for k in range(maxit):
        r = F(x)
        if np.linalg.norm(r) < tol * (1.0 + np.linalg.norm(x)):
            return x, k
        x = x - np.linalg.solve(J(x), r)
        SOLVES[0] += 1
        if not np.all(np.isfinite(x)):
            break
    raise RuntimeError("Newton iteration did not converge")


def run_case(pb, s, tol=1e-10, maxit=20000):
    """s = lambda * L_A^h; returns a dict of results."""
    la = s / pb.LA1                                   # lambda * a
    A = lambda u: -la * (pb.P @ u) + pb.f             # lambda * A(u)
    F = lambda u: pb.R(u) - A(u)
    JF = lambda u: pb.dR(u) + la * pb.P
    us, newton_its = newton(F, JF, np.zeros(pb.n))
    err = lambda u: pb.knorm(u - us)
    out = {"s": s, "unorm": pb.knorm(us), "newton": newton_its}

    # linearised Picard spectral radius at the equilibrium
    T = np.linalg.solve(pb.dR(us), -la * pb.P)
    out["rho"] = max(abs(np.linalg.eigvals(T)))

    # relaxed Picard: u+ = (1-w) u + w S(lambda A(u));  w = 1 is plain Picard
    def relaxed(w, limit=maxit):
        """Returns (outer iterations, linear solves) or None."""
        u = np.zeros(pb.n)
        SOLVES[0] = 0
        for k in range(1, limit + 1):
            rhs = A(u)
            v, _ = newton(lambda z: pb.R(z) - rhs, pb.dR, u)
            u = (1 - w) * u + w * v
            if err(u) < tol:
                return k, SOLVES[0]
            if err(u) > 1e6:
                return None
        return None

    out["picard"] = relaxed(1.0)
    best = (None, None, None)
    for w in np.geomspace(0.003, 1.0, 60):
        res = relaxed(w, maxit if best[0] is None else best[0] - 1)   # cannot beat best
        if res is not None:
            best = (res[0], w, res[1])
    out["relaxed_best"] = best

    # Aitken (vector) dynamic relaxation on the fixed-point residual r = S(lambda A(u)) - u
    u = np.zeros(pb.n)
    w = 0.5
    rprev = None
    k_aitken = None
    SOLVES[0] = 0
    for k in range(1, maxit + 1):
        rhs = A(u)
        v, _ = newton(lambda z: pb.R(z) - rhs, pb.dR, u)
        r = v - u
        if rprev is not None:
            dr = r - rprev
            if dr @ dr > 1e-300:                      # guard against a zero denominator
                w = float(np.clip(-w * (rprev @ dr) / (dr @ dr), -2, 2))
        rprev = r
        u = u + w * r
        if not np.all(np.isfinite(u)) or err(u) > 1e6:
            break                                     # divergence: not converged
        if err(u) < tol:
            k_aitken = (k, SOLVES[0])
            break
    out["aitken"] = k_aitken

    # damped partitioned iteration (this paper) at the optimal step of Corollary 5.3
    m = pb.m
    L = s
    tau = (np.sqrt(L**2 + 4*m*m) - L) / (2*m*L)       # gamma = m since ell_A = 0
    r_guar = np.sqrt((-L**2 + L*np.sqrt(L**2 + 4*m*m)) / (2*m*m))
    u = np.zeros(pb.n)
    worst = 0.0
    its = None
    SOLVES[0] = 0
    for k in range(1, 20 * maxit):
        rhs = A(u)
        v, _ = newton(lambda z: (pb.K @ (z - u)) / tau + pb.R(z) - rhs,
                      lambda z: pb.K / tau + pb.dR(z), u)
        e0, e1 = err(u), err(v)
        if e0 > 1e-9:
            worst = max(worst, e1 / e0)
        u = v
        if err(u) < tol:
            its = (k, SOLVES[0])
            break
    out.update(tau=tau, r_guar=r_guar, worst=worst, damped=its)
    return out


if __name__ == "__main__":
    print("Table 1 (torsion bar): N, q_D^h, l_h = 1/q_D^h  (exact q_D = pi^2/4 = %.4f)"
          % (np.pi**2 / 4))
    for N in (2, 4, 10, 20):
        q = torsion_qDh(N)
        print("  %3d  %.4f  %.4f" % (N, q, 1 / q))

    print("\nHermite strip: Ne, ndof, ||Pi+Pi^T||, m_h, L_A^h(a=1), 1/pi^3")
    for Ne in (5, 10, 20):
        K, G, P, f = hermite_matrices(Ne)
        pb = Panel(Ne)
        print("  %2d  %2d  %.1e  %.4f  %.5f  %.5f"
              % (Ne, K.shape[0], np.linalg.norm(P + P.T), pb.m, pb.LA1, 1 / np.pi**3))

    print("\nCantilever slope load (Remark 11.4): Ne, omega_h, alpha_h, rel. non-normality")
    for Ne in (2, 5, 10):
        om, al, cm = cantilever_abscissae(Ne)
        print("  %2d  %.4f  %.4f  %.3f   (1/alpha_h = %.2f; omega = L^3/(6EI) = %.4f)"
              % (Ne, om, al, cm, 1 / al, 1 / 6))

    pb = Panel(5)
    print("\nTable 2 (10 DOF, EI=L=1, EA=1000, N0=N_E/2, p=1): ||u-u*||_K < 1e-10")
    print("  entries 'a/b' = outer iterations / total linear solves (Newton steps)")
    hdr = ("s", "||u*||_K", "rho_Pic", "Newton", "Picard", "relaxed(best w)", "Aitken",
           "tau_opt", "r_guar", "observed", "damped")
    print("  " + "  ".join(hdr))
    fmt = lambda t: "%d/%d" % t if t else "no conv."
    for s in (0.25, 0.5, 1.0, 3.0):
        o = run_case(pb, s)
        rb = ("%d/%d (w=%.3f)" % (o["relaxed_best"][0], o["relaxed_best"][2],
                                  o["relaxed_best"][1])) if o["relaxed_best"][0] else "none"
        print("  %.2f  %.4f  %.3f  %d  %s  %s  %s  %.4f  %.4f  %.4f  %s" % (
            s, o["unorm"], o["rho"], o["newton"], fmt(o["picard"]), rb,
            fmt(o["aitken"]), o["tau"], o["r_guar"], o["worst"], fmt(o["damped"])))\end{verbatim}
}


\end{document}